\documentclass[11pt,a4paper]{article}
\usepackage[colorlinks=true,linkcolor=blue,citecolor=blue,urlcolor=blue]{hyperref}
\makeatletter
\def\ps@paper{%
  \def\@oddhead{\vbox{\hbox to\textwidth{\small
     {\scshape K. Khachnaoui}\hfil
     {\itshape Mass thresholds for a Kirchhoff equation}}%
     \vskip 2pt\hrule height .3pt}}%
  \let\@evenhead\@oddhead
  \def\@oddfoot{\hfil\small\thepage\hfil}%
  \let\@evenfoot\@oddfoot}
\@addtoreset{equation}{section} \makeatother 

\providecommand{\eqref}[1]{\textup{(\ref{#1})}}
\providecommand{\tfrac}[2]{{\textstyle\frac{#1}{#2}}}
\providecommand{\text}[1]{\mbox{\normalfont #1}}
\providecommand{\operatorname}[1]{\mathop{\mathrm{#1}}\nolimits}
\newcommand{\R}{\mathord{\mathrm{I\mkern-3.9mu R}}}
\newcommand{\RN}{\R^3}
\newtheorem{theorem}{Theorem}[section]
\newtheorem{proposition}[theorem]{Proposition}
\newtheorem{lemma}[theorem]{Lemma}
\newtheorem{corollary}[theorem]{Corollary}
\newtheorem{remark}[theorem]{Remark}
\newcommand{\qedboxmark}{\begingroup\setlength{\fboxsep}{0pt}%
  \fbox{\rule{0pt}{.67em}\rule{.67em}{0pt}}\endgroup}
\providecommand{\ignorespacesafterend}{}
\newenvironment{proof}[1][Proof]{%
  \par\smallskip\noindent\textit{#1.}\enspace\ignorespaces
}{%
  \unskip\nobreak\hfill\penalty50\hskip1em\hbox{}\nobreak\hfill
  \qedboxmark\par\smallskip\ignorespacesafterend}
\newif\ifpaperpdf
\paperpdffalse \ifx\pdfoutput\undefined \else
  \ifnum\pdfoutput>0\relax
    \ifx\pdfliteral\undefined\else\paperpdftrue\fi
  \fi
\fi
\newcommand{\paperlink}[2]{#2}
\newcommand{\ink}[2]{#2}
\ifpaperpdf
  \ifx\pdfpagewidth\undefined\else\pdfpagewidth=\paperwidth\fi
  \ifx\pdfpageheight\undefined\else\pdfpageheight=\paperheight\fi
  \ifx\else
  \fi
  \ifx\pdfstartlink\undefined\else
    \ifx\pdfendlink\undefined\else
      \renewcommand{\paperlink}[2]{\leavevmode\pdfstartlink
        attr{/Border [0 0 0]} user{/Subtype /Link /A << /S /URI /URI (#1) >>}%
        #2\pdfendlink}
    \fi
  \fi
  \ifx\pdfcolorstack\undefined\else
    \renewcommand{\ink}[2]{\pdfcolorstack 0 push {#1 rg}#2\pdfcolorstack 0 pop\relax}
  \fi
\fi
\newcommand{\doi}[1]{\paperlink{https://doi.org/#1}{\texttt{#1}}}
\newcommand{\arxiv}[1]{\paperlink{https://arxiv.org/abs/#1}{\texttt{arXiv:#1}}}

\newcommand{\eps}{\varepsilon}
\newcommand{\dd}{\,\mathrm{d}}
\newcommand{\dx}{\,\mathrm{d}x}
\newcommand{\De}{\mathcal D_\eps}
\newcommand{\Ee}{E_\eps}
\newcommand{\Ie}{I_\eps}
\newcommand{\Ae}{A_\eps}
\newcommand{\Pe}{P_\eps}
\newcommand{\GN}{C_{\mathrm{GN}}}

\newcommand{\cS}{c_{\mathrm S}}
\newcommand{\cE}{c_{\mathrm E}}
\newcommand{\dS}{d_{\mathrm S}}
\newcommand{\dE}{d_{\mathrm E}}

\newcommand{\rad}{\mathrm{rad}}
\newcommand{\dist}{\operatorname{dist}}
\newcommand{\divg}{\operatorname{div}}
\newcommand{\spann}{\operatorname{span}}
\newcommand{\es}{\mathrm{e}}
\newcommand{\mcE}{\mathcal E}
\newcommand{\F}{\mathcal F}

\newcommand{\M}{\mathcal M}
\newcommand{\K}{\mathcal K}
\newcommand{\B}{\mathcal B}
\newcommand{\A}{\mathcal A}
\newcommand{\ip}[2]{\langle #1,#2\rangle}

\newif\ifpaperimages
\paperimagesfalse \ifpaperpdf
  \ifx\pdfximage\undefined\else
    \ifx\pdfrefximage\undefined\else
      \IfFileExists{Stationary.png}{%
       \IfFileExists{Energy.png}{\paperimagestrue}{}}{}
    \fi
  \fi
\fi
\newcommand{\paperpanel}[1]{%
  \pdfximage width .492\linewidth {#1}\pdfrefximage\pdflastximage}
\newcommand{\fallbackplot}{%
\begingroup\footnotesize\setlength{\unitlength}{1bp}
\begin{picture}(428,123)
\ifpaperpdf \put(0,0){\pdfliteral{
 q 1 J 1 j .5 w .33 .39 .45 RG .33 .39 .45 rg
 21 17 m 198 17 l S 22 17 m 22 108 l S
 198 17 m 194 18.4 l 194 15.6 l h f 22 108 m 20.6 104 l 23.4 104 l h f
 233 7 m 233 108 l S 233 37 m 412 37 l S
 412 37 m 408 38.4 l 408 35.6 l h f 233 108 m 231.6 104 l 234.4 104 l h f
 .45 w [.55 1.95] 0 d 22.000 29.400 m 74.650 29.400 l 74.650 17.000 l S
 123.113 41.375 m 123.113 17.000 l S 325.000 37.000 m 325.000 78.500 l S
 [3 2] 0 d 22.000 41.375 m 188.140 41.375 l S
 .66 .23 .14 RG 1 w [] 0 d 23.170 93.207 m
 24.340 88.360 25.510 84.019 26.680 80.083 c
 28.630 73.523 30.580 68.082 32.530 63.428 c
 34.870 57.842 37.210 53.390 39.550 49.703 c
 42.280 45.401 45.010 42.142 47.740 39.562 c
 50.860 36.613 53.980 34.555 57.100 33.061 c
 60.220 31.567 63.340 30.641 66.460 30.086 c
 69.190 29.600 71.920 29.400 74.650 29.400 c
 S
 0 .4 .43 RG 1 w [] 0 d 74.650 29.400 m
 78.550 29.400 82.450 29.806 86.350 30.458 c
 92.200 31.436 98.050 32.964 103.900 34.750 c
 110.304 36.705 116.709 38.975 123.113 41.375 c
 129.579 43.798 136.044 46.357 142.510 48.956 c
 149.140 51.622 155.770 54.333 162.400 57.037 c
 170.980 60.537 179.560 64.025 188.140 67.452 c
 S
 q 233 5 169 98 re W n
 0 .4 .43 RG 1 w [] 0 d 233.000 37.000 m
 235.760 37.000 238.520 37.456 241.280 38.310 c
 244.653 39.353 248.027 40.986 251.400 43.000 c
 256.000 45.747 260.600 49.194 265.200 52.727 c
 269.800 56.260 274.400 59.868 279.000 63.009 c
 282.680 65.521 286.360 67.736 290.040 69.462 c
 293.720 71.188 297.400 72.424 301.080 73.091 c
 303.292 73.492 305.503 73.689 307.715 73.689 c
 311.330 73.689 314.945 73.154 318.560 72.221 c
 320.707 71.666 322.853 70.975 325.000 70.200 c
 329.600 68.540 334.200 66.469 338.800 64.845 c
 342.580 63.510 346.361 62.484 350.141 62.484 c
 354.463 62.484 358.786 63.816 363.108 67.925 c
 366.965 71.592 370.823 77.477 374.680 86.894 c
 377.440 93.632 380.200 102.183 382.960 113.119 c
 385.107 121.625 387.253 131.575 389.400 143.270 c
 391.853 156.635 394.307 172.279 396.760 190.695 c
 398.600 204.508 400.440 219.881 402.280 237.043 c
 S
 .09 .18 .29 RG 1 w [3 2.7] 0 d 233.000 37.000 m
 235.760 37.000 238.520 37.456 241.280 38.309 c
 244.653 39.351 248.027 40.983 251.400 42.988 c
 256.000 45.722 260.600 49.145 265.200 52.611 c
 269.800 56.077 274.400 59.578 279.000 62.525 c
 282.680 64.884 286.360 66.888 290.040 68.319 c
 293.720 69.751 297.400 70.607 301.080 70.773 c
 303.292 70.872 305.503 70.725 307.715 70.326 c
 311.330 69.676 314.945 68.348 318.560 66.437 c
 320.707 65.303 322.853 63.965 325.000 62.469 c
 329.600 59.263 334.200 55.299 338.800 51.323 c
 342.580 48.055 346.361 44.787 350.141 42.164 c
 354.463 39.165 358.786 37.000 363.108 37.000 c
 366.965 37.000 370.823 38.729 374.680 43.410 c
 377.440 46.759 380.200 51.625 382.960 58.544 c
 385.107 63.925 387.253 70.548 389.400 78.698 c
 391.853 88.012 394.307 99.318 396.760 113.084 c
 398.600 123.408 400.440 135.117 402.280 148.426 c
 S
 .66 .23 .14 RG 1 w [.65 2.1] 0 d 233.000 37.000 m
 235.760 37.000 238.520 37.457 241.280 38.309 c
 244.653 39.350 248.027 40.980 251.400 42.979 c
 256.000 45.704 260.600 49.109 265.200 52.528 c
 269.800 55.947 274.400 59.370 279.000 62.179 c
 282.680 64.426 286.360 66.280 290.040 67.500 c
 293.720 68.719 297.400 69.303 301.080 69.109 c
 303.292 68.992 305.503 68.597 307.715 67.913 c
 311.330 66.795 314.945 64.899 318.560 62.286 c
 320.707 60.735 322.853 58.934 325.000 56.920 c
 329.600 52.604 334.200 47.282 338.800 41.618 c
 342.580 36.963 346.361 32.085 350.141 27.579 c
 354.463 22.428 358.786 17.754 363.108 14.805 c
 366.965 12.173 370.823 10.918 374.680 12.201 c
 377.440 13.118 380.200 15.339 382.960 19.374 c
 385.107 22.512 387.253 26.749 389.400 32.354 c
 391.853 38.760 394.307 46.953 396.760 57.381 c
 398.600 65.201 400.440 74.280 402.280 84.824 c
 S
 Q
 .09 .18 .29 RG [] 0 d 3.6 w 74.650 29.400 m 74.660 29.400 l S
 .09 .18 .29 RG [] 0 d 3.6 w 123.113 41.375 m 123.123 41.375 l S
 .09 .18 .29 RG [] 0 d 3.6 w 363.108 37.000 m 363.118 37.000 l S
 0 .4 .43 RG [] 0 d 3.6 w 307.715 73.689 m 307.725 73.689 l S
 0 .4 .43 RG [] 0 d 3.6 w 350.141 62.484 m 350.151 62.484 l S
 Q
}} \else \thinlines \put(22,17){\vector(1,0){176}}
\put(22,17){\vector(0,1){91}} \put(233,7){\vector(0,1){101}}
\put(233,37){\vector(1,0){179}}
\qbezier[21](22,29.4)(48.32,29.4)(74.65,29.4)
\qbezier[5](74.65,29.4)(74.65,23.2)(74.65,17)
\qbezier[10](123.11,41.38)(123.11,29.19)(123.11,17)
\qbezier[17](325,37)(325,57.75)(325,78.5)
\multiput(22,41.38)(6,0){28}{\line(1,0){3}} \linethickness{0.84pt}
\qbezier(23.17,93.21)(24.93,85.96)(26.68,80.08)
\qbezier(26.68,80.08)(29.61,70.33)(32.53,63.43)
\qbezier(32.53,63.43)(36.04,55.15)(39.55,49.70)
\qbezier(39.55,49.70)(43.64,43.35)(47.74,39.56)
\qbezier(47.74,39.56)(52.42,35.23)(57.10,33.06)
\qbezier(57.10,33.06)(61.78,30.87)(66.46,30.09)
\qbezier(66.46,30.09)(70.56,29.38)(74.65,29.40)
\qbezier(74.65,29.40)(80.50,29.44)(86.35,30.46)
\qbezier(86.35,30.46)(95.12,32.00)(103.90,34.75)
\qbezier(103.90,34.75)(113.51,37.73)(123.11,41.38)
\qbezier(123.11,41.38)(132.81,45.04)(142.51,48.96)
\qbezier(142.51,48.96)(152.45,52.97)(162.40,57.04)
\qbezier(162.40,57.04)(175.27,62.30)(188.14,67.45)
\qbezier(233.00,37.00)(237.32,37.01)(241.65,38.43)
\qbezier(241.65,38.43)(245.66,39.74)(249.68,42.01)
\qbezier(249.68,42.01)(253.39,44.10)(257.11,46.73)
\qbezier(257.11,46.73)(260.65,49.23)(264.19,51.95)
\qbezier(264.19,51.95)(267.68,54.64)(271.17,57.31)
\qbezier(271.17,57.31)(274.72,60.03)(278.28,62.51)
\qbezier(278.28,62.51)(282.00,65.11)(285.72,67.22)
\qbezier(285.72,67.22)(289.69,69.48)(293.66,71.00)
\qbezier(293.66,71.00)(297.90,72.62)(302.15,73.27)
\qbezier(302.15,73.27)(306.54,73.93)(310.93,73.55)
\qbezier(310.93,73.55)(315.25,73.17)(319.57,71.95)
\qbezier(319.57,71.95)(323.73,70.76)(327.90,69.11)
\qbezier(327.90,69.11)(331.99,67.48)(336.08,65.85)
\qbezier(336.08,65.85)(340.27,64.18)(344.46,63.17)
\qbezier(344.46,63.17)(348.83,62.10)(353.20,62.73)
\qbezier(353.20,62.73)(357.18,63.31)(361.17,66.27)
\qbezier(361.17,66.27)(364.17,68.52)(367.17,72.67)
\qbezier(367.17,72.67)(369.42,75.79)(371.67,80.24)
\qbezier(371.67,80.24)(373.45,83.78)(375.24,88.29)
\qbezier(375.24,88.29)(376.73,92.05)(378.22,96.58)
\qbezier(378.22,96.58)(379.22,99.62)(380.22,103.03)
\qbezier(233.00,37.00)(234.70,37.00)(236.40,37.23)
\qbezier(238.67,37.62)(240.31,37.98)(241.95,38.52)
\qbezier(244.11,39.32)(245.66,39.94)(247.22,40.71)
\qbezier(249.27,41.77)(250.74,42.58)(252.22,43.48)
\qbezier(254.17,44.71)(255.58,45.63)(257.00,46.61)
\qbezier(258.89,47.94)(260.26,48.93)(261.64,49.95)
\qbezier(263.49,51.33)(264.85,52.35)(266.21,53.37)
\qbezier(268.05,54.76)(269.41,55.79)(270.78,56.80)
\qbezier(272.64,58.16)(274.03,59.17)(275.42,60.13)
\qbezier(277.33,61.43)(278.76,62.39)(280.19,63.28)
\qbezier(282.17,64.47)(283.66,65.33)(285.16,66.11)
\qbezier(287.23,67.12)(288.80,67.85)(290.37,68.45)
\qbezier(292.55,69.21)(294.19,69.73)(295.84,70.08)
\qbezier(298.11,70.49)(299.80,70.74)(301.50,70.79)
\qbezier(303.80,70.77)(305.49,70.69)(307.18,70.42)
\qbezier(309.44,69.97)(311.07,69.58)(312.71,69.01)
\qbezier(314.86,68.19)(316.40,67.54)(317.95,66.75)
\qbezier(319.98,65.66)(321.43,64.83)(322.89,63.89)
\qbezier(324.81,62.60)(326.19,61.64)(327.57,60.61)
\qbezier(329.40,59.20)(330.72,58.16)(332.05,57.07)
\qbezier(333.82,55.59)(335.11,54.50)(336.41,53.39)
\qbezier(338.16,51.88)(339.45,50.76)(340.74,49.65)
\qbezier(342.50,48.15)(343.81,47.04)(345.12,45.97)
\qbezier(346.92,44.54)(348.28,43.48)(349.65,42.51)
\qbezier(351.56,41.21)(353.02,40.26)(354.49,39.48)
\qbezier(356.57,38.49)(358.18,37.79)(359.79,37.41)
\qbezier(362.06,37.04)(363.75,36.90)(365.45,37.22)
\qbezier(367.66,37.88)(369.14,38.47)(370.63,39.53)
\qbezier(372.41,40.99)(373.57,42.06)(374.73,43.47)
\qbezier(376.13,45.31)(377.05,46.62)(377.98,48.17)
\qbezier(379.12,50.19)(379.89,51.62)(380.66,53.24)
\qbezier(381.62,55.34)(382.28,56.84)(382.94,58.49)
\qbezier(383.78,60.66)(384.36,62.20)(384.94,63.87)
\qbezier(385.68,66.05)(386.20,67.62)(386.72,69.30)
\qbezier(387.39,71.50)(387.86,73.10)(388.34,74.80)
\qbezier(388.96,77.05)(389.39,78.66)(389.83,80.35)
\qbezier(390.40,82.61)(390.80,84.23)(391.21,85.94)
\qbezier(391.74,88.20)(392.11,89.83)(392.49,91.52)
\qbezier(392.99,93.80)(393.34,95.45)(393.70,97.16)
\qbezier(394.17,99.45)(394.50,101.10)(394.84,102.80)
\qbezier[3](233.00,37.00)(237.32,37.01)(241.65,38.43)
\qbezier[3](241.65,38.43)(245.66,39.74)(249.68,41.99)
\qbezier[3](249.68,41.99)(253.40,44.08)(257.13,46.68)
\qbezier[3](257.13,46.68)(260.70,49.16)(264.27,51.84)
\qbezier[3](264.27,51.84)(267.81,54.49)(271.36,57.06)
\qbezier[3](271.36,57.06)(275.01,59.70)(278.66,61.97)
\qbezier[3](278.66,61.97)(282.54,64.39)(286.42,66.10)
\qbezier[3](286.42,66.10)(290.61,67.96)(294.81,68.71)
\qbezier[3](294.81,68.71)(299.19,69.50)(303.58,68.86)
\qbezier[3](303.58,68.86)(307.77,68.24)(311.96,66.25)
\qbezier[3](311.96,66.25)(315.70,64.47)(319.44,61.64)
\qbezier[3](319.44,61.64)(322.76,59.12)(326.09,55.88)
\qbezier[3](326.09,55.88)(329.12,52.93)(332.15,49.50)
\qbezier[3](332.15,49.50)(335.00,46.28)(337.85,42.78)
\qbezier[3](337.85,42.78)(340.61,39.40)(343.37,35.92)
\qbezier[3](343.37,35.92)(346.13,32.44)(348.90,29.07)
\qbezier[3](348.90,29.07)(351.78,25.55)(354.67,22.41)
\qbezier[3](354.67,22.41)(357.85,18.94)(361.04,16.34)
\qbezier[3](361.04,16.34)(364.86,13.20)(368.68,12.09)
\qbezier[3](368.68,12.09)(372.90,10.84)(377.12,13.37)
\qbezier[3](377.12,13.37)(380.14,15.21)(383.17,19.68)
\qbezier[3](383.17,19.68)(385.26,22.80)(387.36,27.43)
\qbezier[3](387.36,27.43)(388.98,31.02)(390.60,35.63)
\qbezier[3](390.60,35.63)(391.94,39.45)(393.28,44.04)
\qbezier[3](393.28,44.04)(394.43,47.98)(395.58,52.54)
\qbezier[3](395.58,52.54)(396.60,56.58)(397.62,61.13)
\qbezier[3](397.62,61.13)(398.54,65.24)(399.46,69.78)
\qbezier[3](399.46,69.78)(400.30,73.94)(401.14,78.48)
\qbezier[3](401.14,78.48)(401.57,80.80)(402.00,83.23)
\put(74.65,29.4){\circle*{3.6}} \put(123.11,41.38){\circle*{3.6}}
\put(363.11,37){\circle*{3.6}} \put(307.72,73.69){\circle*{3.6}}
\put(350.14,62.48){\circle*{3.6}} \fi
\put(22,115){\makebox(0,0){$d$}} \put(205,17){\makebox(0,0){$r$}}
\put(18,29.4){\makebox(0,0)[r]{$d_{\mathrm S}$}}
\put(18,41.38){\makebox(0,0)[r]{$d_{\mathrm E}$}}
\put(74.65,8){\makebox(0,0){$1$}}
\put(123.11,8){\makebox(0,0){$\sqrt2$}}
\put(120,90){\makebox(0,0){$d=f(\log r)$}}
\put(233,115){\makebox(0,0){$F_d$}} \put(419,37){\makebox(0,0){$r$}}
\put(226,37){\makebox(0,0){$0$}} \put(325,28){\makebox(0,0){$1$}}
\put(363.1,28){\makebox(0,0){$\sqrt2$}}
\put(292,92){\makebox(0,0){\ink{0 .4 .43}{$d=0.80$}}}
\put(294,18){\makebox(0,0){\ink{.66 .23 .14}{$d=0.88$}}}
\put(352,91){\makebox(0,0){$d=d_{\mathrm E}$}}
\end{picture}
\endgroup%
}
\begin{document}
\thispagestyle{plain}
\begin{center}
\vspace*{1pt}
{\bfseries\LARGE \ink{.09 .18 .29}{Two mass thresholds and exponential concentration}\\[3pt]
\ink{.09 .18 .29}{for a Kirchhoff equation with logarithmic}\\[3pt] \ink{.09 .18 .29}{gradient growth}\par}
\vspace{12pt} {\large Khaled Khachnaoui\par}
\end{center}

\begin{abstract}
We study a normalized Kirchhoff equation in $\RN$ at the
mass-critical power $14/3$. A logarithmic correction of strength
$\eps>0$ to the gradient energy restores coercivity. As
$\eps\downarrow0$, a pair of standing waves appears at a fold before
the larger-gradient wave becomes a global minimizer. We compute both
thresholds in the cube root of the prescribed $L^2$ norm up to an
$O(\eps^2)$ remainder. Their separation in norm is asymptotic to
$15c_*(\frac12\log 2-\frac14)\eps$, where $c_*$ is the unperturbed
threshold. A reduction at fixed mass and gradient norm classifies
all real solutions in the transition range and gives their
constrained Morse indices. The main estimate separates a common
logarithmic term in the flux from a profile correction of order
$\eps$. Beyond this range we prove a concentration law for global
minimizers that remains valid as the norm approaches $c_*$ from
above. At fixed supercritical norm we also compute the first energy
correction for the mountain-pass state.
\end{abstract}
\noindent{\small\textbf{Keywords.} Kirchhoff equation, Orlicz--Sobolev space, prescribed mass, saddle-node bifurcation, constrained Morse index, concentration.}

\section{Introduction and main results}\label{s:intro}

At what mass does a normalized standing wave first appear, and at
what mass does it minimize the energy globally? On the whole space,
a wave can be a constrained local minimizer even when spreading the
mass over larger regions gives a lower energy. This raises a
quantitative question when coercivity is supplied by a term that
tends to zero. We address this question for a Kirchhoff equation in
which a small logarithmic perturbation changes the cost of large
gradients.

Let $a,b>0$, $\eps>0$ and $p=14/3$. Define
\begin{equation}\label{e:young}
 \Phi_\eps(s)=\frac{s^2}{2}\bigl(1+\eps\log(1+s^2)\bigr),\qquad
 \De(u)=2\int_{\RN}\Phi_\eps(|\nabla u|)\dx .
\end{equation}
The associated flux is
\[
 \Ae(\xi)=\left(1+\eps\log(1+|\xi|^2)
                  +\eps\frac{|\xi|^2}{1+|\xi|^2}\right)\xi .
\]
We seek real solutions $(u,\lambda)$ of
\begin{equation}\label{e:main}
 \left\{\begin{array}{@{}r@{\;}c@{\;}l@{}}
 \displaystyle -(a+b\De(u))\divg\Ae(\nabla u) &=& \displaystyle \lambda u+|u|^{p-2}u \qquad\text{in }\RN,\\
 \displaystyle \int_{\RN}u^2\dx &=& \displaystyle c^2 ,
 \end{array}\right.
\end{equation}
where $c>0$ is prescribed and $\lambda\in\R$ is unknown. Throughout
the paper, the mass parameter $c$ denotes the $L^2$ norm. The
integrated mass is $c^2$. Unless indicated otherwise all integrals
are taken over $\RN$.

The natural space for any fixed $\eps>0$ is
\[
 X=W^{1,\Phi_1}(\RN)
 =\left\{u\in H^1(\RN):\int|\nabla u|^2\log(1+|\nabla u|^2)\dx<\infty\right\}.
\]
Writing $N(u)=\|u\|_p^p$, we set
\begin{equation}\label{e:energy}
 \Ee(u)=\frac a2\De(u)+\frac b4\De(u)^2-\frac1p N(u),\qquad
 S_c=\{u\in X:\|u\|_2=c\},\qquad \Ie(c)=\inf_{S_c}\Ee .
\end{equation}
A weak solution is a critical point of $\Ee|_{S_c}$ in the sense of
Section~\ref{s:tools}.

\subsection{Why the logarithm enters the Kirchhoff coefficient}
The Kirchhoff law assigns the stiffness $a+bs$ to a total
deformation $s$. Here the local density fixes the deformation
through $s=\De(u)$. With this choice the elastic part of
\eqref{e:energy} is
\[
 \frac12\int_0^{\De(u)}(a+b\tau)\dd\tau
      =\frac a2\De(u)+\frac b4\De(u)^2 .
\]
Differentiating the upper limit supplies the local flux $\Ae$, while
the integrand at that limit gives the common factor $a+b\De(u)$. In
particular, for fixed $u\in X$,
\[
 \left.\frac{d}{d\eps}\Ee(u)\right|_{\eps=0}
 =\frac{a+b\|\nabla u\|_2^2}{2}
     \int|\nabla u|^2\log(1+|\nabla u|^2)\dx .
\]
The same logarithmic correction therefore changes both the local
stress and the stiffness felt throughout the domain.

One way to obtain the correction is to differentiate the family
$s^2(1+s^2)^\eta/2$ with respect to $\eta$ at zero. The correction
to $\Phi_0(s)$ is of order $\eps s^4$ near zero and is asymptotic to
$\eps s^2\log s$ at infinity. This choice preserves the leading
power in the sense of regular variation and still makes the
correction comparable to the quadratic density when $\eps\log s$ is
of order one. This explains why a perturbation of size $\eps$ can
select a gradient scale exponential in $1/\eps$.

\subsection{The critical balance and related problems}
For $t>0$ write $T_tu(x)=t^{3/2}u(tx)$. This dilation preserves the
$L^2$ norm. In the unperturbed energy, the nonlocal term and the
focusing term scale alike precisely when $3(p-2)/2=4$. The exponent
$14/3$ is therefore critical for the quartic Kirchhoff energy under
the mass constraint. It lies below the Sobolev exponent six.

Jeanjean~\cite{Jeanjean} developed a variational approach to
semilinear equations with prescribed norm. For the classical
Kirchhoff functional, Ye~\cite{Ye,YeCritical} and Zeng and
Zhang~\cite{ZZ} studied sharp existence criteria and the role of the
critical exponent. Let $\GN$ be the best constant in the inequality
\begin{equation}\label{e:gn}
  N(u)\le\GN\|u\|_2^{2/3}\|\nabla u\|_2^4,\qquad u\in H^1(\RN).
\end{equation}
The sharp interpolation theory of Weinstein~\cite{Weinstein} gives
an optimizer. Define
\begin{equation}\label{e:constants}
 c_*=\left(\frac{bp}{4\GN}\right)^{3/2},\qquad
 \mu(c)=(c/c_*)^{1/3},\qquad \ell=\sqrt{\frac{a}{5b}}.
\end{equation}
For $\eps=0$, \eqref{e:gn} gives
\[
 E_0(u)\ge \frac a2\|\nabla u\|_2^2
       +\frac b4(1-\mu(c)^2)\|\nabla u\|_2^4.
\]
Equality holds along the dilations of a normalized optimizer. Thus
the infimum on the $H^1$ sphere is zero and unattained for $c\le
c_*$, and is $-\infty$ for $c>c_*$. This calculation also explains
why the limit $\eps\downarrow0$ is singular.

Two distinct mass scales also arise in the three-dimensional
cubic--quintic Schr\"odinger equation. In the notation of Killip,
Oh, Pocovnicu and Vi\c{s}an~\cite[Theorems 4.1 and 5.2]{KOPV}, the
infimum of the energy first becomes attainable at integrated mass
$M(Q_1)$, whereas a nonzero function of zero virial exists already
at $4M(Q_1)/(3\sqrt3)$. Vanishing virial is a necessary condition
for a standing wave. Identifying the first mass of an actual
critical point requires a further argument. Lewin and Rota
Nodari~\cite{LRN} studied uniqueness and nondegeneracy at fixed
frequency for double-power equations and related the mass--frequency
curve to constrained minimization. Jeanjean and Lu~\cite{JL}
constructed positive-energy local minima and mountain-pass solutions
for coercive semilinear energies. In the present problem the first
critical point is located by classifying all profiles in the
transition range.

Nonhomogeneous diffusion changes the competition between spreading
and concentration. Baldelli and Yang~\cite{BY} treated several mass
regimes for the $(2,q)$-Laplacian. Baldelli and Ikoma~\cite{BI}
studied the intermediate powers and obtained solutions of both signs
of the energy. In these problems two different homogeneities can be
compared by powers of the dilation parameter.

Arora, Crespo-Blanco and Winkert~\cite{ACW} studied a logarithmic
double phase operator on bounded domains with energy density
\[
 \frac{s^{p(x)}}{p(x)}+
       m(x)\frac{s^{q(x)}}{q(x)}\log(\mathrm e+s).
\]
For comparison, taking both exponents equal to two and a positive
constant weight gives the same order of growth at infinity as
\eqref{e:young}. At zero its logarithmic term is quadratic. In our
spatially homogeneous problem the perturbation is quartic at zero,
and the integral of the density also determines a nonlocal
coefficient. Indeed, dilation replaces $|\nabla u|^2$ inside the
logarithm by $t^5|\nabla u|^2$.

Kirchhoff equations in spaces of nonstandard growth have also
received attention. Colasuonno and Perera~\cite{CP} investigated
critical double-phase equations and a nonlocal Kirchhoff
counterpart. Bendib and Khiddi~\cite{BK} obtained infinitely many
negative-energy solutions in an Orlicz--Sobolev setting. El
Ouardani, Aberqi and Elmassoudi~\cite{EAE} studied existence in
Musielak--Orlicz--Zygmund spaces. In the normalized Kirchhoff
equation considered by Li, Zhou and Han~\cite{LZH}, the term $u\log
u^2$ enters the reaction. In \eqref{e:main}, the logarithm acts on
the gradient and its integral changes the Kirchhoff coefficient. At
the critical power, the leading competition is between two terms of
the same homogeneity, with a correction of size $\eps\log t$. We
compute how this correction separates the two thresholds and changes
the concentration scale.

\subsection{Thresholds and the transition range}
Let $Q_c$ be the positive radial optimizer of \eqref{e:gn} centered
at the origin and normalized by $\|Q_c\|_2=c$ and $\|\nabla
Q_c\|_2=1$. Write
\begin{equation}\label{e:entropy}
 Q_*=Q_{c_*},\qquad h_c=\int|\nabla Q_c|^2\log|\nabla Q_c|^2\dx,
 \qquad h_*=h_{c_*},
\end{equation}
where $0\log 0=0$. We distinguish the two parameters
\begingroup\setlength{\arraycolsep}{0.14em}
\begin{eqnarray}
 c_{\mathrm S}(\eps) &=& \inf\{c>0:\Ee|_{S_c}\text{ has a critical point}\},\label{e:cS}\\
 c_{\mathrm E}(\eps) &=& \inf\{c>0:\Ie(c)<0\}.\label{e:cE}
\end{eqnarray}
\endgroup
We count two solutions as equivalent if they differ by a translation
and a constant sign. The definition of $c_{\mathrm S}$ includes all
real weak solutions. Our first result shows that global minimization
is then governed by a single threshold $c_E(\varepsilon)$, which
lies strictly above $c_*$.

\begin{theorem}\label{t:energy}
For every $\eps>0$, $\Ee$ is coercive and bounded below on $S_c$ for
every $c>0$. One has $c_*<\cE(\eps)<\infty$ and
\[
 \begin{array}{c|ccc}
   &0<c<\cE(\eps)&c=\cE(\eps)&c>\cE(\eps)\\ \hline
   \Ie(c)&0&0&<0\\
   \text{attainment}&\text{no}&\text{yes}&\text{yes}
 \end{array}
\]
Whenever the infimum is attained, a nonnegative radial decreasing
minimizer can be chosen.
\end{theorem}

The scale that resolves the difference between the two thresholds is
described by
\begin{equation}\label{e:window}
 c_\eps(d)=c_*\left[1+5\eps\left(\log\frac{\ell}{\sqrt\eps}
                       +\frac{h_*}{5}+d\right)\right]^3 .
\end{equation}
For small $\eps$ this gives a positive norm on each bounded $d$
interval. We shall also use its inverse and the abbreviations
\[
 W_\eps=\log\frac{\ell}{\sqrt\eps},\qquad
 \widehat d_\eps(c)=\frac{\mu(c)-1}{5\eps}-W_\eps-\frac{h_*}{5},
 \qquad \chi_\eps=9\eps W_\eps .
\]
The limiting critical values and the stationary curve are
\begin{equation}\label{e:de}
 \dS=\frac34,\qquad \dE=\frac{1+\log 2}{2},\qquad
 f(z)=z+\frac14+\frac12\es^{-2z}.
\end{equation}
The variable $z$ is the logarithm of the rescaled gradient norm,
\begin{equation}\label{e:z}
 z=\log\left(\frac{\sqrt\eps}{\ell}\|\nabla u\|_2\right).
\end{equation}
Theorem \ref{t:energy} places $c_E(\varepsilon)$ above $c_*$, but it
does not say how far, nor whether critical points exist at smaller
masses. The next result answers both questions: it locates the two
thresholds up to $o(\varepsilon)$ and counts all solutions for $c\le
c_\eps(d_{\max})$ with $d_{\max}>\dE$
\begin{theorem}\label{T2}
For $j\in\{\mathrm S,\mathrm E\}$ the thresholds satisfy
\begin{equation}\label{e:expand}
 \left(\frac{c_j(\eps)}{c_*}\right)^{1/3}
   =1+5\eps\left(W_\eps+\frac{h_*}{5}+d_j\right)
                    -45\eps^2W_\eps+O(\eps^2).
\end{equation}
In particular,
\begin{equation}\label{e:gap}
 \cE(\eps)-\cS(\eps)=
 15c_*\left(\frac{\log2}{2}-\frac14\right)\eps
 (1+10\eps W_\eps)+O(\eps^2).
\end{equation}
Fix $d_{\max}>\dE$. For all sufficiently small $\eps>0$, the number
of solution orbits of \eqref{e:main} for $0<c\le c_\eps(d_{\max})$
is
\[
 \left\{\begin{array}{@{}ll@{}}
 0&\text{if }c<\cS(\eps),\\
 1&\text{if }c=\cS(\eps),\\
 2&\text{if }\cS(\eps)<c\le c_\eps(d_{\max}).
 \end{array}\right.
\]
Every orbit has a positive radial representative and a negative
multiplier. In the two-solution range, label the representatives
$u_-,u_+$ by increasing gradient norm. Then $u_-$ is a mountain-pass
point of positive energy and $u_+$ is a strict local minimum modulo
translations. The latter has positive energy below $\cE(\eps)$, zero
energy at $\cE(\eps)$, and negative energy above it. It is a global
minimizer exactly when $c\ge\cE(\eps)$ in this range.
\end{theorem}

In particular $c_j(\eps)=c_\eps(d_j)+O(\eps^2|\log\eps|)$. Here the
cube in \eqref{e:window} is essential. Expanding the norm itself
only to first order would omit a term of order $\eps^2|\log\eps|^2$.
Having counted the solutions, we now explain how they are organized.
The two orbits lie on a single curve which folds at
$c=c_S(\varepsilon)$, and their constrained Morse indices are
determined by the side of the fold on which they lie.
\begin{theorem}\label{t:fold}
In the range of Theorem \ref{T2}, the solutions are parametrized, up
to the stated symmetries, by a curve $d=d_\eps(z)$ in the
coordinates \eqref{e:window} and \eqref{e:z}. On a fixed compact
interval containing the relevant scales,
\[
 d_\eps(z)=f(z)-\chi_\eps+O(\eps)\qquad\text{in }C^2.
\]
The curve has a unique nondegenerate minimum at $z_\eps=O(\eps)$,
with $c_\eps(d_\eps(z_\eps))=\cS(\eps)$. The constrained Morse
indices of $u_-$ and $u_+$ are one and zero, respectively. At each
simple point the constrained kernel consists precisely of the
translations. At the fold the index is zero and the kernel has one
additional radial direction.
\end{theorem}

\begin{figure}[tbp]
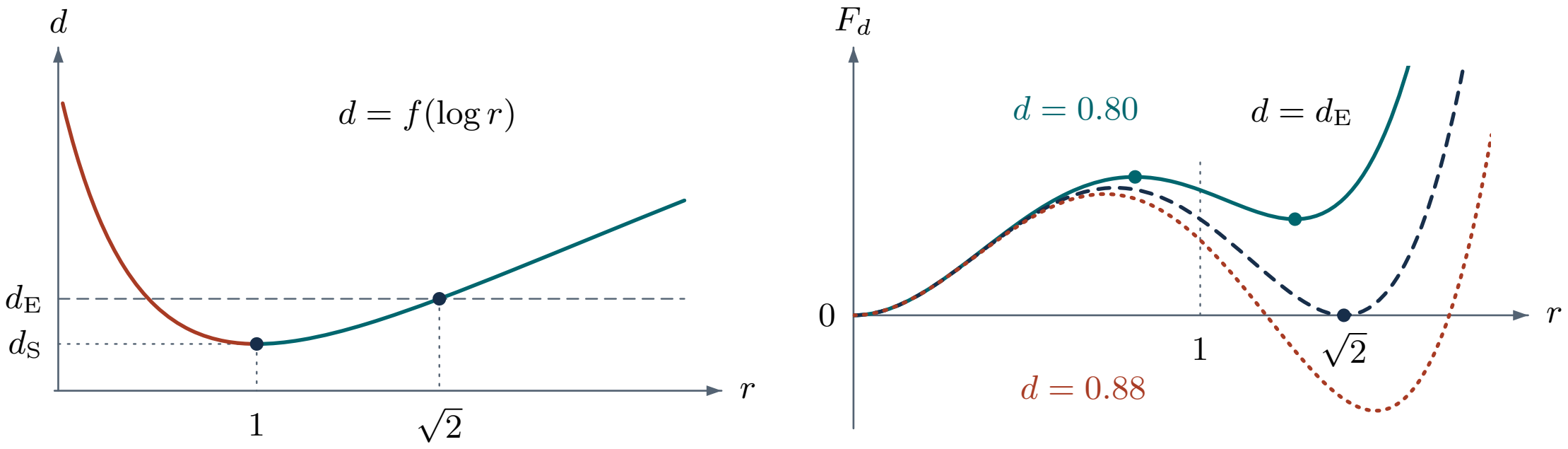

\centering \ifpaperimages
  \noindent\hbox to\linewidth{\paperpanel{Stationary.png}\hfil
                      \paperpanel{Energy.png}}%
\else
  \fallbackplot
\fi \caption{The fold at $r=1$ and the zero-energy state at
$r=\sqrt2$ on the limiting stationary curve (left). On the
large-gradient branch the local minimum of $F_d$ is positive for
$d=0.80$, zero for $d=\dE$ (dashed curve) and negative for $d=0.88$
(right).} \label{fig:limit}
\end{figure}

For fixed $d>\dS$ the limiting scales satisfy $f(z_\pm)=d$ with
$z_-<0<z_+$. If $r_\pm=\es^{z_\pm}$, then
\begin{equation}\label{e:limitlevel}
 \frac{\sqrt\eps}{\ell}\|\nabla u_\pm\|_2\longrightarrow r_\pm,\qquad
 \frac{10b\eps}{a^2}\Ee(u_\pm)\longrightarrow
 F_d(r_\pm),\qquad F_d(r)=r^2+r^4(\log r-d).
\end{equation}
The two values in \eqref{e:de} have separate origins, as illustrated
in Figure~\ref{fig:limit}. The equation $F_d'(r)=0$ first has a
double root at $r=1$ when $d=\dS$. The local minimum first reaches
zero at $r=\sqrt2$ when $d=\dE$. A computation on the trial family
$T_t Q_c$ alone would leave open the possibility of other critical
profiles. We prove that the constrained profile selected at each
scale minimizes the energy on the entire set with those two
prescribed norms. This also gives the energy barrier near the fold
in Corollary~\ref{c:barrier}.

\subsection{Concentration beyond the transition range}
For $c>0$ let $\mathcal O_c$ denote the orbit of $Q_c$ under
translations and multiplication by $\pm1$. We allow the prescribed
norm to depend on $\eps$. We use $\widehat d_\eps(c)$ for its
inverse coordinate and reserve $d_\eps(z)$ for the stationary graph
of Theorem~\ref{t:fold}.

\ifpaperimages\newpage\fi

Theorems \ref{T2} and \ref{t:fold} describe masses at distance
$O(\varepsilon|\log\varepsilon|)$ from $c_*$. When $c>c_*$ is kept
fixed, global minimizers concentrate at an exponentially small
length scale. The next theorem determines this scale, including the
constant in front of the exponential, together with the energy and
the limit profile.
\begin{theorem}\label{T4}
Fix $\bar c>c_*$. Let $c=c(\eps)\in(c_*,\bar c]$ satisfy $\widehat
d_\eps(c)\to+\infty$ as $\eps\downarrow0$. Put
\[
 \xi_\eps=\frac{\mu(c)-1}{5\eps},\qquad
 s_c=-\frac14-\frac{h_c}{5}.
\]
For all sufficiently small $\eps$ the infimum $\Ie(c)$ is attained.
For every choice of global minimizers $u_\eps$ with $t_\eps=\|\nabla
u_\eps\|_2$, we have
\begingroup\setlength{\arraycolsep}{0.14em}
\begin{eqnarray}
 t_\eps &=& \exp(\xi_\eps+s_c)(1+o(1)),\label{e:rate}\\
 \Ie(c) &=& -\frac{5b\mu(c)}8\,\eps t_\eps^4(1+o(1)),\label{e:irate}\\
 \dist_{H^1}(T_{1/t_\eps}u_\eps,\mathcal O_c)&\longrightarrow&0.\label{e:profile}
\end{eqnarray}
\endgroup
The errors are uniform over $\widehat d_\eps(c)\ge m(\eps)$,
$c\in(c_*,\bar c]$, for every $m(\eps)\to+\infty$. In particular, if
also $c\to c_*$, then
\[
 t_\eps=\frac{\ell}{\sqrt\eps}
 \exp\bigl(\widehat d_\eps(c)-1/4\bigr)(1+o(1)),\qquad
 \Ie(c)=-\frac{5b}{8}\eps t_\eps^4(1+o(1)).
\]
\end{theorem}

The last two formulas agree with the large-$d$ behavior of the
limiting branch. Indeed, $z_+(d)=d-1/4-\es^{-2z_+(d)}/2$ and
$F_d(\es^{z_+})\sim-\es^{4z_+}/4$ as $d\to\infty$. Theorem~\ref{T4}
justifies the joint limit even for arbitrarily slow divergence of
$\widehat d_\eps(c)$. It also covers every fixed $c>c_*$.

The mountain-pass solution has a different limit.
Proposition~\ref{p:continuation} continues $u_-$ from the fold to
any fixed norm $c>c_*$ for sufficiently small $\eps$. Its gradient
norm tends to $\sqrt{a/(b(\mu(c)^2-1))}$ and its energy stays
positive and bounded. The two solutions therefore have different
length scales at the same fixed norm.

The estimates needed for the two regimes differ. In the transition
range we solve a problem with two constraints and estimate two
derivatives of its remaining scalar equation. For global minimizers
beyond that range the derivative bounds need no longer be uniform. A
truncation estimate on the distribution of $|\nabla u|$ gives the
sharp prefactor directly.

Section~\ref{s:tools} establishes the variational identities and the
spectral estimate for $Q_c$. Section~\ref{s:min} proves
Theorem~\ref{t:energy} and localizes all possible solution scales.
In Sections~\ref{s:proj} and~\ref{s:classification} we construct the
constrained profiles and prove the fold and the energy comparison.
Section~\ref{s:index} computes the constrained index.
Section~\ref{s:concentration} proves the uniform concentration law
and continues the mountain-pass branch.

\section{Variational and spectral preliminaries}\label{s:tools}
\subsection{The energy space and a weak Pohozaev identity}
For each fixed $\eps>0$, $\Phi_\eps$ is equivalent to $\Phi_1$ up to
positive constant factors. We use the Luxemburg norm on $L^{\Phi_1}$
and the equivalent norm $\|u\|_{H^1}+\|\nabla u\|_{L^{\Phi_1}}$ on
$X$. Indeed, $H^1(\RN)\subset L^2\cap L^4$ controls the modular of
$u$. Since
\[
 2\le\frac{s\Phi_\eps'(s)}{\Phi_\eps(s)}\le4\qquad(s>0),
\]
both the Young function and its conjugate satisfy the doubling
condition. In particular $X$ is reflexive, smooth compactly
supported functions are dense, and bounded modulars give bounded
Luxemburg norms. We refer to Harjulehto and H\"ast\"o~\cite{HH} for
these standard facts. The functional $\Ee$ is of class $C^1$ on $X$,
with
\begin{equation}\label{e:first}
 \Ee'(u)[w]=(a+b\De(u))\int\Ae(\nabla u)\cdot\nabla w\dx
      -\int |u|^{p-2}u w\dx .
\end{equation}
For instance, the conjugate modular of $\Phi_\eps'(s)$ is
$s\Phi_\eps'(s)-\Phi_\eps(s)\le3\Phi_\eps(s)$. Norm convergence of
the gradients thus implies convergence of the fluxes in the
conjugate space by the doubling condition, uniform integrability and
tightness. Indeed if $\nabla u_n\to\nabla u$ in $L^{\Phi_1}$, the
modulars of $\nabla u_n$ are bounded pointwise by a constant times
$\Phi_1(|\nabla u|)+\Phi_1(|\nabla u_n-\nabla u|)$, whose second
term tends to zero in $L^1$. This proves the derivative assertion by
integration along line segments. A weak solution satisfies
$\Ee'(u)[w]=\lambda\int uw\dx$ for every $w\in X$.

Define
\[
 \beta_1(u)=\int\frac{|\nabla u|^4}{1+|\nabla u|^2}\dx,\qquad
 \Pe(u)=(a+b\De(u))\bigl(\De(u)+\tfrac52\eps \beta_1(u)\bigr)-\tfrac4p N(u).
\]
A change of variables shows that
$\Pe(u)=\frac{d}{ds}\Ee(T_{\es^s}u)|_{s=0}$. The map $s\mapsto
T_{\es^s}u$ need only be continuous into $X$ for a general $u$. We
justify stationarity under dilation separately.

\begin{lemma}\label{l:poho}
Every weak solution of \eqref{e:main} satisfies $\Pe(u)=0$ and
\begin{equation}\label{e:negative}
 \lambda c^2=-\frac17 N(u)-\frac32\eps(a+b\De(u)) \beta_1(u)<0.
\end{equation}
\end{lemma}
\begin{proof}
Put $M_u=a+b\De(u)$, $g(s)=\lambda s+|s|^{p-2}s$ and $G(s)=\lambda
s^2/2+|s|^p/p$. First $g(u)\in L^2$. To see this, use
$u\min\{|u|,k\}$ as a test function. Its derivative as a scalar
function of $u$ is at least $\min\{|u|,k\}$ almost everywhere. Since
$\Ae(\xi)\cdot\xi\ge|\xi|^2$, we get
\[
 a\int\min\{|u|,k\}|\nabla u|^2\dx
     \le |\lambda|\|u\|_3^3+\|u\|_{p+1}^{p+1}.
\]
The right-hand side is finite. Passage to the limit and the Sobolev
inequality applied to $|u|^{3/2}\in H^1$ give $u\in L^9$.
Interpolation yields $u\in L^{2(p-1)}$.

For $Y\in C_c^1(\RN,\RN)$ let $u_s(x)=u(x+sY(x))$. For $|s|$ small
this is a bi-Lipschitz change of variables and $u_s\in X$. Convexity
and the weak equation imply
\[
 M_u\int\bigl(\Phi_\eps(|\nabla u_s|)-\Phi_\eps(|\nabla u|)\bigr)\dx
       \ge\int g(u)(u_s-u)\dx .
\]
The difference quotient on the right converges after integration to
$\int g(u)Y\cdot\nabla u\dx$ by $H^1$ approximation and the uniform
Jacobian bounds. On the left change variables before
differentiating. The growth bound on $s\Phi_\eps'(s)$ supplies an
integrable majorant. Taking both signs of $s$ gives
\[
 M_u\int\bigl(\Ae(\nabla u)\cdot (DY)^T\nabla u
         -\Phi_\eps(|\nabla u|)\divg Y\bigr)\dx=-\int G(u)\divg Y\dx .
\]
The last identity uses $\nabla G(u)=g(u)\nabla u\in L^1$, obtained
by truncation. Choose $Y(x)=x\chi(x/R)$ with $\chi=1$ on the unit
ball and compact support. The terms containing $\nabla\chi$ vanish
by integrability as $R\to\infty$. The resulting identity and the
test $w=u$ give
\[
 M_u(-\De(u)/2+\eps \beta_1(u))=-3\lambda c^2/2-3N(u)/p,\qquad
 M_u(\De(u)+\eps \beta_1(u))=\lambda c^2+N(u).
\]
Elimination of $\lambda$ gives $\Pe=0$ since $3(p-2)/2=4$.
Subtraction gives \eqref{e:negative}.
\end{proof}

\subsection{Sharp interpolation and compactness}
For $c>0$ write
\[
 \M_c=\{v\in X:\|v\|_2=c,\ \|\nabla v\|_2=1\},\qquad
 g_c(v)=\left(\frac{N(v)}{\GN c^{2/3}}\right)^{1/2}.
\]
We also use $g_c$ on $H^1$. It takes values at most one whenever
$\|v\|_2\le c$ and $\|\nabla v\|_2=1$. By the Euler equation for
\eqref{e:gn}, the symmetry theorem of Gidas, Ni and
Nirenberg~\cite{GNN} and the uniqueness theorem of
Kwong~\cite{Kwong}, the optimizers with both norms fixed form
$\mathcal O_c$. In detail, the modulus of a real optimizer is again
an optimizer and solves a semilinear equation with positive
coefficients. Elliptic regularity, positivity and decay give a
strictly positive radial profile after translation. By continuity
the original optimizer has constant sign as well. Differentiation of
the sharp quotient gives
\begin{equation}\label{e:Q}
 -b\mu(c)^2\Delta Q_c+\omega_c Q_c=Q_c^{p-1},\qquad
 \omega_c=\frac{b\mu(c)^2}{6c^2}.
\end{equation}
In particular $\omega_*=\omega_{c_*}$. The functions $Q_c$ and their
derivatives decay exponentially. With $\alpha=c/c_*$ we have
\begin{equation}\label{e:rescaleQ}
 Q_c(x)=\alpha^{-1/2}Q_*(x/\alpha),\qquad h_c=h_*-3\log\alpha .
\end{equation}

\begin{lemma}\label{l:compact}
Let $c_n\to c>0$, $\|v_n\|_2\le c_n$, $\|\nabla v_n\|_2=1$, and
$g_{c_n}(v_n)\to1$. Then $\dist_{H^1}(v_n,\mathcal O_c)\to0$.
\end{lemma}
\begin{proof}
On each unit cube $K$ the local Sobolev inequality and interpolation
give $\|v_n\|_{L^{10/3}(K)}^{10/3}\le
C\|v_n\|_{L^2(K)}^{4/3}\|v_n\|_{H^1(K)}^2$. If the largest local
$L^2$ norm on the lattice cubes went to zero, summation and
interpolation with $L^6$ would give $N(v_n)\to0$. Thus, after
translations and a subsequence, there is a nonzero weak limit $v$ in
$H^1$, with almost everywhere convergence. Write $\theta=\|\nabla
v\|_2^2\in(0,1]$. The Br\'ezis--Lieb lemma~\cite{BL}, Hilbert space
splitting and \eqref{e:gn} yield
\[
 1\le\theta^2+(1-\theta)^2\le1.
\]
Here both $L^2$ norms in the splitting are bounded above by
$c+o(1)$. Hence $\theta=1$, and the equality $N(v)=\GN c^{2/3}$
forces $\|v\|_2=c$. We obtain strong convergence and the claimed
identification. The subsequence argument applies to every
subsequence.
\end{proof}

\subsection{The two constraints remove the scaling directions}
Let $Q=Q_*$ and set
\[
 \mathcal L=-b\Delta+\omega_*-(p-1)Q^{p-2},\quad
 \mathcal T=\{w\in H^1:\ (w,Q)_2=(\nabla w,\nabla Q)_2=0\}.
\]
Here and below $(\cdot,\cdot)_2$ denotes the real $L^2$ pairing. We
use the classical nondegeneracy $\ker\mathcal
L=\spann\{\partial_1Q,\partial_2Q,\partial_3Q\}$, see Chang,
Gustafson, Nakanishi and Tsai~\cite[Lemma 2.1]{CGNT} after
rescaling.

\begin{lemma}\label{l:gap}
There is a constant $\kappa>0$ such that
\begin{equation}\label{e:spectral}
 \ip{\mathcal Lw}{w}\ge\kappa\|w\|_{H^1}^2
 \quad\text{for }w\in\mathcal T,\quad (w,\partial_jQ)_2=0,\quad 1\le j\le3 .
\end{equation}
\end{lemma}
\begin{proof}
The two constraint differentials are independent. Indeed the
pairings of $Q$ and $x\cdot\nabla Q$ with the two normals are the
columns of
\[
 \left(\begin{array}{cc}c_*^2&-3c_*^2/2\\1&-1/2\end{array}\right).
\]
Since $Q$ maximizes $N$ at fixed norms, the second variation of
$b\|\nabla w\|_2^2/2+\omega_*\|w\|_2^2/2-N(w)/p$ at $Q$ is
nonnegative on $\mathcal T$. If equality holds, polarization on
$\mathcal T$ gives $\mathcal Lw\in\spann\{Q,-\Delta Q\}$. The
identities
\[
 \mathcal L Q=-(p-2)Q^{p-1},\qquad
 \mathcal L(x\cdot\nabla Q)=-2b\Delta Q
\]
show that $w$ is a linear combination of $Q$, $x\cdot\nabla Q$ and
the translations. The matrix above and the translation conditions
force $w=0$. Finally the potential term is compact as a quadratic
form on $H^1$ by local compactness and decay. A normalized sequence
contradicting \eqref{e:spectral} would have zero weak limit, which
would force its coercive part to vanish.
\end{proof}

\begin{remark}\label{r:align}
We will repeatedly use the following consequence. If unit vectors in
$H^1$ satisfy the five orthogonality conditions in
\eqref{e:spectral} up to $o(1)$, their quadratic forms are bounded
below by $\kappa/2$ for large indices. This follows by projection
along the five fixed directions above. A function sufficiently close
to $\mathcal O_{c_*}$ can be signed and translated so that its
difference from $Q$ is $L^2$-orthogonal to all $\partial_jQ$. This
follows from the implicit function theorem applied to the three
pairings, whose translation Jacobian is the invertible Gram matrix
of $\partial_jQ$ up to sign. One may differentiate the translated
test functions in these pairings.
\end{remark}

\section{Logarithmic control and localization of the scales}\label{s:min}

Every $u\in S_c$ has the unique representation $u=T_t v$ with
$v\in\M_c$ and $t=\|\nabla u\|_2$. Define
\begingroup\setlength{\arraycolsep}{0.14em}
\begin{eqnarray}
 H_t(v) &=& \int|\nabla v|^2\log(1+t^5|\nabla v|^2)\dx,\label{e:H}\\
 L_t(v) &=& \|\nabla v\|_2^2+\eps H_t(v),\qquad
 \beta_t(v)=\int |\nabla v|^2\frac{t^5|\nabla v|^2}{1+t^5|\nabla v|^2}\dx.\label{e:L}
\end{eqnarray}
\endgroup
In particular $\De(T_t v)=t^2 L_t(v)$ and $\beta_1(T_t
v)=t^2\beta_t(v)$. For brevity put $L=L_t(v)$, $\beta=\beta_t(v)$,
$\mu=\mu(c)$ and $g=g_c(v)$. On $\M_c$ we have $L=1+\eps H_t(v)$ and
\begingroup\setlength{\arraycolsep}{0.14em}
\begin{eqnarray}
 \Ee(T_t v) &=& \frac a2 t^2 L+\frac b4 t^4(L^2-\mu^2g^2),\label{e:exact}\\
 \frac{\Pe(T_t v)}{bt^4} &=& \left(\frac{a}{bt^2}+L\right)\left(L+\frac52\eps\beta\right)-\mu^2g^2 .
 \label{e:Pexact}
\end{eqnarray}
\endgroup
The following estimate retains the part of the gradient detected by
the reaction. This is essential on $\RN$, where a sequence may
spread part of its gradient over sets of unbounded measure.

\begin{lemma}\label{l:log}
For $t\ge1$, $\|v\|_2\le c$ and $\|\nabla v\|_2=1$,
\begin{equation}\label{e:trunc}
 H_t(v)\ge 5g_c(v)\log t-C.
\end{equation}
The constant is uniform for $c$ in compact subsets of $(0,\infty)$.
If $c_n\to c>0$, $t_n\to\infty$ and $v_n$ satisfy the same norm
bounds with $c_n$ and converge to $Q_c$ in $H^1$ up to signs and
translations, then
\begin{equation}\label{e:fatou}
 \liminf_n\bigl(H_{t_n}(v_n)-5g_{c_n}(v_n)\log t_n\bigr)\ge h_c .
\end{equation}
On the optimizers,
\begin{equation}\label{e:test}
 H_t(Q_c)=5\log t+h_c+o(1)\qquad(t\to\infty)
\end{equation}
locally uniformly in $c>0$.
\end{lemma}
\begin{proof}
For $0<y<1$ set $w=(|v|-\sqrt y)_+$ and $m_v(y)=\int_{\{|\nabla
v|>y\}}|\nabla v|^2\dx$. We have
\[
 \||v|-w\|_p\le c^{2/p}y^{(p-2)/(2p)}=c^{2/p}y^{2/7},\qquad
 \|\nabla w\|_2^2\le m_v(y)+y^2|\{|v|>\sqrt y\}|\le m_v(y)+c^2y.
\]
First apply the triangle inequality in $L^p$ to obtain
\[
 \|v\|_p\le\|w\|_p+c^{2/p}y^{2/7}.
\]
Both $L^p$ norms are bounded uniformly by \eqref{e:gn}. Raising this
last inequality to the power $p/2$ preserves the order of the error
because $s\mapsto s^{p/2}$ is Lipschitz on bounded intervals. Divide
by $\sqrt{\GN}\,c^{1/3}$ and use \eqref{e:gn} for $w$ with
$\|w\|_2\le c$. Since $y\le y^{2/7}$, we obtain
\begin{equation}\label{e:distribution}
 g_c(v)\le g_c(w)+Cy^{2/7}\le m_v(y)+Cy^{2/7}.
\end{equation}
Tonelli's theorem gives the exact representation
\begin{equation}\label{e:layers}
 H_t(v)-g_c(v)\log(1+t^5)=
 \int_0^\infty \frac{2y}{y^2+t^{-5}}
   \bigl(m_v(y)-g_c(v)\mathbf1_{(0,1)}(y)\bigr)\dd y .
\end{equation}
By \eqref{e:distribution} the negative part of the integrand is
bounded by $2Cy^{-5/7}\mathbf1_{(0,1)}(y)$, proving \eqref{e:trunc}.

For \eqref{e:fatou} translate and sign the profiles first. Strong
$L^2$ convergence of their gradients implies $m_{v_n}(y)\to
m_{Q_c}(y)$ at every continuity point of the latter distribution.
Also $g_{c_n}(v_n)\to1$. Fatou's lemma applied to \eqref{e:layers}
gives the lower bound
\[
 \int_0^\infty\frac2y\bigl(m_{Q_c}(y)-\mathbf1_{(0,1)}(y)\bigr)\dd y=h_c .
\]
The last equality follows by integrating separately below and above
one, using $\|\nabla Q_c\|_2=1$. The integral is finite by
exponential decay. Finally, $H_t(Q_c)-5\log t=\int|\nabla
Q_c|^2\log(t^{-5}+|\nabla Q_c|^2)\dx$. Dominated convergence and
\eqref{e:rescaleQ} prove \eqref{e:test}.
\end{proof}

\subsection{Global minimization}
\begin{proof}[Proof of Theorem~\ref{t:energy}]
Fix $\eps>0$. We first show that any family with $c$ in a compact
subset of $(0,\infty)$ and $\Ee(u)$ bounded above is bounded in $X$.
If $t\to\infty$ on a subsequence, \eqref{e:exact} gives
$L^2\le\mu^2g^2+o(1)$. Since $L\ge1$, $g$ is bounded away from zero.
Then \eqref{e:trunc} contradicts boundedness of $L$. For bounded
$t$, \eqref{e:gn} bounds $N(u)$, and the energy controls $\De(u)$.
This proves coercivity. The lower bound follows as well, since a
sequence of energy tending to $-\infty$ would have bounded $N(u)$.

Testing with $T_t Q_c$ as $t\downarrow0$ gives $\Ie(c)\le0$. For
$c\le c_*$ every admissible function has positive energy by
\eqref{e:exact}. To vary the norm without changing the pointwise
gradient values, put $u^{[s]}(x)=s u(x/s)$. Then
\begin{equation}\label{e:mass}
 \|u^{[s]}\|_2=s^{5/2}\|u\|_2,\qquad
 \Ee(u^{[s]})=\frac a2s^3\De(u)+\frac b4s^6\De(u)^2-\frac{s^{p+3}}p N(u).
\end{equation}
As $p+3>6$, this is negative for large $s$, and is strictly below
$s^6\Ee(u)$ for $s>1$. By continuity the negative set of $\Ie$ is
the open ray $(\cE(\eps),\infty)$.

Choose $c_n\downarrow\cE(\eps)$ from above and $u_n\in S_{c_n}$ with
$\Ee(u_n)<0$. The P\'olya--Szeg\H{o} inequality for convex
integrands~\cite{Bianchi} allows us to take $u_n$ nonnegative,
radial and nonincreasing. By \eqref{e:exact},
\begin{equation}\label{e:nonvanish}
 t_n^2\ge\frac{2a}{b(\mu(c_n)^2-1)},\qquad
 N(u_n)\ge\frac{pa}2 t_n^2 .
\end{equation}
Thus the reaction does not vanish. By the bounds above a subsequence
converges weakly in $X$ and strongly in $L^p$ to some $u\ne0$. For
the latter convergence, use local compactness and the uniform bound
$u_n(x)\le C|x|^{-3/2}$ from monotonicity and the $L^2$ bound.
Convex lower semicontinuity gives $\Ee(u)\le0$. If
$\|u\|_2<\cE(\eps)$, increasing the norm to $\cE(\eps)$ by
\eqref{e:mass} gives negative energy there. This is impossible. Thus
$\Ie(\cE(\eps))=0$ is attained and $\cE(\eps)>c_*$.

For $c>\cE(\eps)$ take a rearranged minimizing sequence. Its limit
satisfies $\Ee(u)\le\Ie(c)<0$ and is nonzero. Any loss of norm would
give a competitor with energy strictly below $\Ie(c)$ by
\eqref{e:mass}. Finally, if a zero minimum were attained below
$\cE(\eps)$, a small increase in norm would give negative energy
still below that threshold.
\end{proof}

\subsection{No solutions outside a bounded range of rescaled gradients}
Write $d=\widehat d_\eps(c)$ for the inverse coordinate in
\eqref{e:window}. We initially impose only an upper bound on $d$.

\begin{lemma}\label{l:localize}
Fix $d_{\max}\in\R$. For all sufficiently small $\eps>0$, every
solution with $0<c\le c_\eps(d_{\max})$ has $c>c_*$ and $|z|+|d|\le
C_{d_{\max}}$. As $\eps\to0$ along any such sequence,
\begin{equation}\label{e:prior}
 L\to1,\qquad g\to1,\qquad
 \dist_{H^1}(v,\mathcal O_{c_*})\to0,\qquad
 \frac{\lambda}{t^4}\to-\omega_* .
\end{equation}
\end{lemma}
\begin{proof}
By Lemma~\ref{l:poho} and \eqref{e:Pexact},
\[
 1\le L<\mu g,\qquad
 \frac{a}{bt^2}\le\mu^2g^2-L^2\le\mu^2-1.
\]
Consequently $c>c_*$, $\mu\to1$, $g\to1$, $L\to1$ and $t\to\infty$.
Since $a/(bt^2)=5\eps\es^{-2z}$, \eqref{e:trunc} gives
\begin{equation}\label{e:trap}
 \frac{5\es^{-2z}}{\mu g+L}
 \le\frac{\mu g-L}{\eps}
 \le \frac{g-1}{\eps}+g h_*+5g(d-z)+C .
\end{equation}
As $g\le1$ and $d\le d_{\max}$, this bounds $z$ above. It also
bounds $z$ below since $\es^{-2z}$ dominates $1+|z|$ at $-\infty$.
The same inequality then bounds $d$ below. Lemma~\ref{l:compact}
gives the profile assertion. Divide \eqref{e:negative} by $t^4$ and
use $\beta\le1$ and $N(v)\to bp/4$ to conclude.
\end{proof}

\section{Reduction at fixed mass and gradient norm}\label{s:proj}

In this section $(z,d)$ ranges in an arbitrary fixed compact
rectangle. Set
\[
 t=\ell\eps^{-1/2}\es^z,\qquad c=c_\eps(d),\qquad
 \delta_\eps=\eps(1+|\log\eps|).
\]
For a general $v\in X$ define the rescaled functional and flux
\begingroup\setlength{\arraycolsep}{0.14em}
\begin{eqnarray}
 \mcE_z(v) &=& t^{-4}\Ee(T_t v)
   =\frac{a}{2t^2}L_t(v)+\frac b4 L_t(v)^2-\frac1p N(v),\label{e:resenergy}\\
 \A_t(\xi) &=& \left(1+\eps\log(1+t^5|\xi|^2)
              +\eps\frac{t^5|\xi|^2}{1+t^5|\xi|^2}\right)\xi,\qquad
 K_t(v)=a/t^2+b L_t(v).\label{e:resflux}
\end{eqnarray}
\endgroup
The dependence on $\eps$ is implicit. In particular
$\A_t(\xi)=t^{-5/2}\Ae(t^{5/2}\xi)$ and $L_t'(v)[w]=2\int
\A_t(\nabla v)\cdot\nabla w\dx$. Our auxiliary problem has two
multipliers,
\begin{equation}\label{e:proj}
 \left\{\begin{array}{@{}r@{\;}c@{\;}l@{}}
 \displaystyle -\divg\bigl(K_t(v)\A_t(\nabla v)-\sigma\nabla v\bigr) &=& \displaystyle \nu v+|v|^{p-2}v,\\
 \displaystyle \|v\|_2^2 &=& \displaystyle c^2,\qquad\|\nabla v\|_2^2=1.
 \end{array}\right.
\end{equation}
A solution with $\sigma=0$ gives a solution of \eqref{e:main} with
$\lambda=t^4\nu$. The second constraint removes the dilation
direction before the scale is selected.

\subsection{A radial space for the auxiliary equation}
We use the Banach space
\[
 Y=\{w\in H^1_{\rad}(\RN):\nabla w\in L^\infty\},\qquad
 \|w\|_Y=\|w\|_{H^1}+\|\nabla w\|_\infty .
\]
Interpolation gives $Y\hookrightarrow W^{1,6}\hookrightarrow
L^\infty$ and $Y\hookrightarrow X$. The bounded-gradient norm is
useful because the derivative of the logarithmic flux is unbounded
on the entire gradient space.

\begin{lemma}\label{l:resolvent}
Let $R=(-\Delta+1)^{-1}$. For a radial $g\in L^2\cap L^6$ and a
radial vector field $F(x)=F_0(|x|)x/|x|$ in $L^2\cap L^\infty$,
\[
 \|R(g-\divg F)\|_Y
 \le C\bigl(\|g\|_2+\|g\|_6+\|F\|_2+\|F\|_\infty\bigr).
\]
\end{lemma}
\begin{proof}
The weak solution $w$ is radial by uniqueness, and the energy bound
controls its $H^1$ norm. Integrating the radial equation in
distributions yields, for almost every $s>0$,
\[
 w'(s)=F_0(s)+s^{-2}\int_0^s \rho^2(w(\rho)-g(\rho))\dd\rho .
\]
The integration constant is zero since a nonzero multiple of
$s^{-2}$ is not square integrable near zero with measure $s^2\dd s$.
By H\"older's inequality, the integral term is bounded by
$Cs^{1/2}\|w-g\|_6$ for $s\le1$ and $Cs^{-1/2}\|w-g\|_2$ for
$s\ge1$. This gives the claim.
\end{proof}

\begin{proposition}\label{p:implicit}
On every fixed compact $(z,d)$ rectangle and for sufficiently small
$\eps$, problem \eqref{e:proj} has a unique solution
\[
 (V,\nu,\sigma)=(V_\eps(z,d),\nu_\eps(z,d),\sigma_\eps(z,d))
\]
in a fixed neighborhood of $(Q_*,-\omega_*,0)$ in $Y\times\R^2$. It
is $C^2$ in $(z,d)$ and satisfies, uniformly there,
\begingroup\setlength{\arraycolsep}{0.14em}
\begin{eqnarray}
 \|V-Q_*\|_Y+|\nu+\omega_*|+|\sigma| &\le& C\delta_\eps,\label{e:zeroest}\\
 \|\partial^\alpha V\|_Y+|\partial^\alpha\nu|+
       |\partial^\alpha\sigma| &\le& C\eps\qquad(1\le|\alpha|\le2).
 \label{e:derest}
\end{eqnarray}
\endgroup
Here $\partial^\alpha$ denotes parameter derivatives. Moreover
$V>0$.
\end{proposition}
\begin{proof}
Apply $R$ to the first equation after moving its right-hand side to
the left, and append $(\|v\|_2^2-c^2)/2$ and $(\|\nabla
v\|_2^2-1)/2$. Denote the resulting map on $Y\times\R^2$ by
$\F_\eps$. Its limit $\F_0$ uses $\A_t(\xi)=\xi$, $K_t(v)=b\|\nabla
v\|_2^2$ and $c=c_*$. The limit vanishes at $U_*=(Q_*,-\omega_*,0)$.

\smallskip\noindent\emph{Invertibility.}
Write $Q=Q_*$ and $k=(\nabla Q,\nabla w)_2$. The derivative at the
limit sends $(w,\alpha,\gamma)$ to
\begin{equation}\label{e:border}
 \left(R\bigl[\mathcal Lw-\alpha Q+(2bk-\gamma)(-\Delta Q)\bigr],\
     (Q,w)_2,\ k\right).
\end{equation}
It is an isomorphism first on $H^1_{\rad}\times\R^2$. Indeed,
prescribe the last two components using $Q,x\cdot\nabla Q$ as in
Lemma~\ref{l:gap}. Solve for the remaining vector on $\mathcal T\cap
H^1_{\rad}$ by coercivity. The residual belongs to the span of the
two normals and determines the two scalar unknowns uniquely. This
construction bounds the inverse. If the first datum is $y\in Y$, the
equation for $w$ has principal term $-b\Delta w$ and right-hand side
$-\Delta y$ plus a radial function bounded in $L^2\cap L^6$ by the
data and the $H^1$ estimate. Adding $bw$ on both sides and applying
Lemma~\ref{l:resolvent} upgrades the inverse to $Y\times\R^2$.

\smallskip\noindent\emph{Parameter bounds.}
For $|\xi|\le M$ and $t$ in the specified range, direct
differentiation gives
\begingroup\setlength{\arraycolsep}{0.14em}
\begin{eqnarray}
 \|D_\xi \A_t-I\| &\le& C_M\delta_\eps,\qquad
 |\A_t(\xi)-\xi|\le C_M\delta_\eps|\xi|,\label{e:flux1}\\
 |\partial_z^j \A_t(\xi)| &\le& C\eps|\xi|,\qquad
 \|D_\xi\partial_z^j \A_t\|\le C\eps\quad(j=1,2),\label{e:flux2}\\
 \|D_\xi^2 \A_t\| &\le& C\eps t^{5/2}\le C\eps^{-1/4}.\label{e:flux3}
\end{eqnarray}
\endgroup
For the last estimate write $\A_t(\xi)=\xi+\eps
t^{-5/2}P(t^{5/2}\xi)$, where
$P(\eta)=(\log(1+|\eta|^2)+|\eta|^2/(1+|\eta|^2))\eta$. Its second
derivative is bounded. The $z$ derivatives follow by applying
$5s\partial_s$ to $\log(1+s)+s/(1+s)$, with $s=t^5|\xi|^2$.

For clarity, the corresponding superposition maps act from gradients
in $L^2\cap L^\infty$ to $L^2\cap L^\infty$. Their first derivatives
are pointwise products, and the second derivatives use one factor in
$L^2$ and one in $L^\infty$ for the $L^2$ estimate. Uniform
continuity on bounded sets of the finite-dimensional derivatives
gives Fr\'echet differentiability for each fixed $\eps$. The
reaction is $C^2$ from $Y$ to $L^2\cap L^6$ by the same argument.
The scalar $L_t$ is controlled by its integral and its derivative
formula, with $\partial_z L_t=5\eps\beta_t$ at fixed $v$.

With $U=(v,\nu,\sigma)$ and $\theta=(z,d)$, Lemma~\ref{l:resolvent}
now gives on a fixed bounded neighborhood of $U_*$
\begingroup\setlength{\arraycolsep}{0.14em}
\begin{eqnarray*}
 \|\F_\eps-\F_0\|_{C^1_U} &\le& C\delta_\eps,\qquad
 \|D^2_U\F_\eps\|\le C(1+\eps^{-1/4}),\\
 \|D_\theta\F_\eps\|+\|D^2_{\theta\theta}\F_\eps\|
    +\|D^2_{\theta U}\F_\eps\| &\le& C\eps .
\end{eqnarray*}
\endgroup
Indeed, the first two $z$ derivatives of $a/t^2$ are $O(\eps)$ and
the first two $d$ derivatives of $c_\eps(d)^2$ are $O(\eps)$. The
mixed bound uses \eqref{e:flux2}, without differentiating twice in
$\xi$.

Let $\mathcal I_*$ denote the inverse of \eqref{e:border}. On a
sufficiently small fixed ball around $U_*$ the map $U\mapsto
U-\mathcal I_*\F_\eps(U,\theta)$ is a contraction with constant at
most $1/2$, uniformly for small $\eps$. Its displacement at the
center is $O(\delta_\eps)$. This proves existence, uniqueness there,
\eqref{e:zeroest} and a uniform inverse bound for $D_U\F_\eps$.
Implicit differentiation yields first derivatives $O(\eps)$ and
second derivatives bounded by
$C(\eps+\eps^2+\eps^{-1/4}\eps^2)=O(\eps)$, proving
\eqref{e:derest}. Radial distributional equations obtained this way
hold against all tests by averaging them over rotations.

\smallskip\noindent\emph{Sign and regularity.}
We have $K_t(V)-\sigma\ge b/2$ and $-\nu\ge\omega_*/2$ for small
$\eps$. Testing with the negative part, with the corresponding sign,
yields $C\|V_-\|_{H^1}^2\le\|V_-\|_p^p$. Since $\|V_-\|_p\to0$,
Sobolev embedding implies $V_-=0$. Put
\[
 m(q)=K_t(V)\left(1+\eps\log(1+t^5q^2)
              +\eps\frac{t^5q^2}{1+t^5q^2}\right)q-\sigma q .
\]
Then $m'\ge b/2$ and the continuous radial representative satisfies
\begin{equation}\label{e:ode}
 m(V'(s))=-s^{-2}\int_0^s \rho^2\bigl(\nu V(\rho)+V(\rho)^{p-1}\bigr)\dd\rho .
\end{equation}
Hence $V'(s)=O(s)$ near zero and $V$ is $C^2$, including at zero by
taking the limit of $V'(s)/s$ in \eqref{e:ode}. A zero at $s>0$
would give zero derivative and hence the identically zero solution
by ODE uniqueness. A zero at the origin would give
$\sup_{[0,s]}|V|\le Cs^2\sup_{[0,s]}|V|$ for small $s$, also
impossible.
\end{proof}

\subsection{The remaining multiplier}
Define
\begin{equation}\label{e:J}
 J_\eps(z,d)=\frac{10b\eps}{a^2}\Ee(T_t V_\eps(z,d)),\qquad
 G_\eps(z,d)=\frac{\sigma_\eps(z,d)}{10b\eps}.
\end{equation}

\begin{proposition}\label{p:scalar}
On every fixed compact rectangle in $(z,d)$, with $c=c_\eps(d)$, we
have
\begingroup\setlength{\arraycolsep}{0.14em}
\begin{eqnarray}
 G_\eps(z,d) &=& \mu(c)\bigl(f(z)-d-\chi_\eps\bigr)
                          +O_{C^2}(\eps),\label{e:C2}\\
 J_\eps(z,d) &=& \mu(c)F_{d+\chi_\eps}(\es^z)
                          +O_{C^2}(\eps),\label{e:Jlimit}\\
 \partial_z J_\eps(z,d) &=& 4\es^{4z}G_\eps(z,d).\label{e:Jder}
\end{eqnarray}
\endgroup
The last identity is exact. In particular, the $C^2$ errors relative
to $f(z)-d$ and $F_d(\es^z)$ are $O(\eps(1+|\log\eps|))$.
\end{proposition}
\begin{proof}
In the next formulas $L=L_t(V)$ and $\beta=\beta_t(V)$. Applying the
inner variation proof of Lemma~\ref{l:poho} to \eqref{e:proj} gives
\begin{equation}\label{e:sigma}
 \frac{\sigma}{b}=
 (5\eps\es^{-2z}+L)(L+\tfrac52\eps\beta)-\frac{4N(V)}{bp}.
\end{equation}
Indeed the frozen gradient integrand is
$K_t(V)|\xi|^2(1+\eps\log(1+t^5|\xi|^2))/2-\sigma|\xi|^2/2$, which
is convex because $K_t(V)-\sigma>0$. The contribution of the last
term to the mass-preserving variation is $-\sigma\|\nabla
V\|_2^2=-\sigma$. Equivalently, \eqref{e:sigma} yields $\Pe(T_t
V)=t^4\sigma$. At fixed $d$, $V_z$ is tangent to both constraints,
so $\mcE_z'(V)[V_z]=0$. Differentiating $t^4\mcE_z(V)$ gives
\eqref{e:Jder}.

All error bounds below include the parameter derivatives of order at
most two unless we specify a pointwise bound.

\smallskip\noindent\emph{Comparison with the optimizer at the same norm.}
We first prove
\[
  \max_{|\alpha|\le2}\|\partial^\alpha(V-Q_c)\|_Y\le C\eps .
\]
The coarser bound \eqref{e:zeroest} would leave a squared logarithm
when the reaction is expanded and divided by $\eps$. To see the
gain, put $\tau=t^{-5}$ and split off the scalar part of the flux,
\[
 \A_t(\xi)=\alpha_t\xi+\eps P_\tau(\xi),\qquad
 \alpha_t=1+5\eps\log t,\qquad
 P_\tau(\xi)=\left(\log(\tau+|\xi|^2)+
                 \frac{|\xi|^2}{\tau+|\xi|^2}\right)\xi .
\]
For $|\xi|\le M$ and $0<\tau\le1$,
\[
 |P_\tau(\xi)|\le C_M(|\xi|^{1/2}+|\xi|),\qquad
 \|D_\xi P_\tau(\xi)\|\le C_M(1+|\log\tau|).
\]
The first bound follows from $|\xi|\,|\log|\xi|^2|\le C|\xi|^{1/2}$
near zero. Exponential decay and \eqref{e:rescaleQ} now bound
$P_\tau(\nabla Q_c)$ uniformly in $L^2\cap L^\infty$.

Use the same contraction as in Proposition~\ref{p:implicit},
evaluated at
\[
 U^\circ=(Q_c,-\omega_c,K_t(Q_c)\alpha_t-b\mu(c)^2).
\]
This triple is within $O(\delta_\eps)$ of $U_*$ and satisfies both
constraints. By \eqref{e:Q} the first component of its residual
equals $-\eps K_t(Q_c)R\divg P_\tau(\nabla Q_c)$. Its $Y$ norm is
$O(\eps)$ by Lemma~\ref{l:resolvent}. The contraction constant $1/2$
thus gives $\|U-U^\circ\|_{Y\times\R^2}\le C\eps$ at the fixed
point. For the derivatives use \eqref{e:derest} and
$\|\partial_d^jQ_{c_\eps(d)}\|_Y=O(\eps)$ for $j=1,2$, which follows
from \eqref{e:rescaleQ} and exponential decay.

\smallskip\noindent\emph{The reaction.}
For $w=V-Q_c$ the constraints yield
\[
 (Q_c,w)_2=-\tfrac12\|w\|_2^2,\qquad
 (\nabla Q_c,\nabla w)_2=-\tfrac12\|\nabla w\|_2^2.
\]
Therefore \eqref{e:Q} gives $N'(Q_c)[w]=-p(b\mu(c)^2\|\nabla
w\|_2^2+\omega_c\|w\|_2^2)/2$. Taylor's formula and the preceding
estimate give
\begin{equation}\label{e:Nexp}
 \frac{4N(V)}{bp}=\mu(c)^2+O(\eps^2).
\end{equation}
Indeed, $4N(Q_c)/(bp)=\mu(c)^2$ and $N$ has four continuous
derivatives bounded on bounded $H^1$ sets since $4<p<6$.
Differentiating the integral remainder twice preserves the two
factors of order $\eps$.

\smallskip\noindent\emph{The logarithmic integral.}
We claim that
\begin{equation}\label{e:Hexp}
 H_t(V)=5\log t+h_c+O(\eps),\qquad \beta_t(V)=1+O(\eps).
\end{equation}
In the difference $H_t(V)-H_t(Q_c)$ the coefficient of $5\log t$ is
$2(\nabla Q_c,\nabla w)_2+\|\nabla w\|_2^2=0$. Accordingly set
\[
 \mathcal S_t(v)=H_t(v)-5\log t\,\|\nabla v\|_2^2
     =\int|\nabla v|^2\log(\tau+|\nabla v|^2)\dx .
\]
At the level of values, the inequalities $\log(1+x)\le2\sqrt x$ and
$x/(1+x)\le\sqrt x/2$ for $x\ge0$ imply
\[
 |\mathcal S_t(Q_c)-h_c|+|1-\beta_t(Q_c)|
 \le C\sqrt{\tau}\,\|\nabla Q_c\|_1=O(\eps^{5/4}).
\]
On the segment from $Q_c$ to $V$ the profile derivative of $\mathcal
S_t$ has density $2P_\tau(\nabla v)$, bounded in $L^2$ by the
estimate at $Q_c$ and $C(1+\log t)\|\nabla w\|_2=O(\delta_\eps)$.
The second profile derivative has norm at most $C(1+\log t)$. These
bounds prove the first value estimate.

For $j=0,1,2$ the density of the explicit derivative
$\partial_z^j\beta_t$ at fixed profile is
\[
 |\xi|^2(5s\partial_s)^j\frac{s}{1+s},\qquad s=t^5|\xi|^2 .
\]
Its gradient in $\xi$ is bounded by $C|\xi|$ and its Hessian by $C$,
as follows by differentiation. For $j=1,2$ its absolute value is at
most $C|\xi|^2/(1+s)$. Thus at $Q_c$ the explicit derivatives for
$j=1,2$ are $O(\sqrt\tau)$, and replacing $Q_c$ by $V$ costs
$O(\eps)$ for all three values of $j$. By \eqref{e:derest} the chain
rule gives the second estimate in \eqref{e:Hexp} in $C^2$.

Finally, at fixed $v$, $\partial_z\mathcal
S_t(v)=5(\beta_t(v)-\|\nabla v\|_2^2)$ and $\partial_z^2\mathcal
S_t(v)=5\partial_z\beta_t(v)$. Both are $O(\eps)$ at $V$, and the
mixed profile and $z$ derivative is bounded. The only second-order
term with a logarithmic bound is $O(\eps^2(1+\log t))$ after
composition with $V$. Since the first two $d$ derivatives of $h_c$
are $O(\eps)$, this proves \eqref{e:Hexp} with the claimed
differentiability.

\smallskip\noindent\emph{The common shift.}
By \eqref{e:rescaleQ} and \eqref{e:window},
\[
 h_c-h_*=-9\log\mu(c)=-45\eps W_\eps+O(\eps)
                    =-5\chi_\eps+O(\eps)
\]
in $C^2$, since $\eps^2(1+|W_\eps|)^2=O(\eps)$. Using $L=1+\eps
H_t(V)$ and \eqref{e:Nexp} gives
\begin{equation}\label{e:cancel}
 L-\mu(c)=5\eps(z-d-\chi_\eps)+O(\eps^2),\qquad
 L^2-\frac{4N(V)}{bp}=10\eps\mu(c)(z-d-\chi_\eps)+O(\eps^2).
\end{equation}
Insert these estimates in \eqref{e:sigma}. The terms
$5\eps\es^{-2z}L$ and $\frac52\eps L\beta$ supply the remaining two
terms in $10\eps\mu(c)f(z)$, proving \eqref{e:C2}. The identity
\[
 J_\eps(z,d)=\es^{2z}L+
       \frac{\es^{4z}}{10\eps}\left(L^2-\frac{4N(V)}{bp}\right)
\]
then proves \eqref{e:Jlimit}. The unshifted estimates follow from
$\mu(c)-1=O(\delta_\eps)$ and $\chi_\eps=O(\delta_\eps)$.
\end{proof}

\section{Classification of solutions and separation of the thresholds}\label{s:classification}

The implicit function theorem gave uniqueness only for radial
profiles close to $Q_*$ in $Y$. A weak solution obtained from the a
priori bounds is close in $H^1$ and may initially lack both symmetry
and a gradient bound. We bridge this difference by comparing the two
gradient integrals through convexity.

\subsection{A comparison on the two-constraint set}
Let
\[
 \K_z(w)=\frac{a}{2t^2}L_t(w)+\frac b4 L_t(w)^2 .
\]
Since $\xi\mapsto |\xi|^2\log(1+t^5|\xi|^2)$ is convex, for all
$w,v\in X$
\begingroup\setlength{\arraycolsep}{0.14em}
\begin{eqnarray}
 \K_z(w)-\K_z(v)-\K_z'(v)[w-v] &\ge& \frac{K_t(v)}2\|\nabla(w-v)\|_2^2,\label{e:sconv}\\
 (\K_z'(w)-\K_z'(v))[w-v] &\ge& \frac{K_t(w)+K_t(v)}2\|\nabla(w-v)\|_2^2.\label{e:mon}
\end{eqnarray}
\endgroup
In fact the left side of \eqref{e:sconv} is the sum of
$K_t(v)\bigl(L_t(w)-L_t(v)-L_t'(v)[w-v]\bigr)/2$ and
$b(L_t(w)-L_t(v))^2/4$. Interchanging $v,w$ and adding proves
\eqref{e:mon}.

\begin{proposition}\label{p:exhaust}
On any fixed compact rectangle and for all sufficiently small $\eps$
the following conclusions hold.
\begin{enumerate}
\item[(i)] $V_\eps(z,d)$ minimizes $\mcE_z$ on $\M_{c_\eps(d)}$, uniquely up to sign and translation.
\item[(ii)] If $u$ solves \eqref{e:main} with the specified coordinates $(z,d)$, then $T_{1/t}u$ coincides with $V_\eps(z,d)$ up to sign and translation. In particular $\sigma_\eps(z,d)=0$.
\end{enumerate}
\end{proposition}
\begin{proof}
We first record a fact about nearby profiles. Suppose $\eps\to0$ and
let $V=V_\eps(z,d)$ and $w\in\M_c$ tend to $Q=Q_*$ in $H^1$, after
signing and translating $w$ as in Remark~\ref{r:align}. Write
$h=w-V$. Radial symmetry of $V$ gives $(h,\partial_jQ)_2=0$. The two
constraints give
\begin{equation}\label{e:equalnorm}
 (V,h)_2=-\tfrac12\|h\|_2^2,\qquad
 (\nabla V,\nabla h)_2=-\tfrac12\|\nabla h\|_2^2 .
\end{equation}
If $h\ne0$, then $h/\|h\|_{H^1}$ satisfies the orthogonality
conditions of Lemma~\ref{l:gap} up to $o(1)$. In particular
\begin{equation}\label{e:nearcoercive}
 \ip{\mathcal L h}{h}\ge(\kappa/2)\|h\|_{H^1}^2 .
\end{equation}

For (i), suppose there is a sequence of inequivalent competitors $w$
with $\mcE_z(w)\le \mcE_z(V)$. The latter tends to zero by
\eqref{e:Jlimit} and $t\asymp\eps^{-1/2}$. Since $L_t(w)\ge1$ and
$N(w)\le\GN c^{2/3}\to bp/4$, we must have $L_t(w)\to1$ and
$g_c(w)\to1$. Lemma~\ref{l:compact} allows the alignment above.
Recall that $\mcE_z'(V)[h]=\nu(V,h)_2+\sigma(\nabla V,\nabla h)_2$.
Using \eqref{e:sconv}, \eqref{e:equalnorm} and Taylor's formula for
$N$ gives
\begingroup\setlength{\arraycolsep}{0.14em}
\begin{eqnarray*}
 2\bigl(\mcE_z(w)-\mcE_z(V)\bigr) &\ge& (K_t(V)-\sigma)\|\nabla h\|_2^2-\nu\|h\|_2^2\\
 &&\quad -(p-1)\int |V|^{p-2}h^2\dx+o(\|h\|_{H^1}^2)\\
  &=& \ip{\mathcal Lh}{h}+o(\|h\|_{H^1}^2).
\end{eqnarray*}
\endgroup
The last line uses $V\to Q$ in $L^p$ and \eqref{e:zeroest}. This
contradicts \eqref{e:nearcoercive}.

For (ii) argue again by contradiction with a sequence $\eps\to0$. By
Lemma~\ref{l:localize}, $w=T_{1/t}u$ can be aligned as above. Its
equation reads $\mcE_z'(w)=\widetilde\nu w$ in duality, where
$\widetilde\nu=\lambda/t^4\to-\omega_*$. Subtract the projected
equation and test by $h$. The two norm identities imply
\begin{equation}\label{e:sub}
 (\mcE_z'(w)-\mcE_z'(V))[h]
   =\tfrac12(\widetilde\nu+\nu)\|h\|_2^2+\tfrac12\sigma\|\nabla h\|_2^2.
\end{equation}
In \eqref{e:mon} both coefficients $K_t$ tend to $b$. Moreover
\[
 \int(|w|^{p-2}w-|V|^{p-2}V)h\dx
    =(p-1)\int Q^{p-2}h^2\dx+o(\|h\|_{H^1}^2)
\]
by continuity of the second derivative of $N$ on $H^1$. Thus
\eqref{e:sub} implies $0\ge\ip{\mathcal Lh}{h}+o(\|h\|_{H^1}^2)$,
impossible for $h\ne0$. Once the profiles agree, the mass-preserving
identity \eqref{e:sigma} and Lemma~\ref{l:poho} give $\sigma=0$.
\end{proof}

\subsection{The scalar equation and the fold}
Fix $d_{\max}>\dE$. By Lemma~\ref{l:localize}, every solution for
$c\le c_\eps(d_{\max})$ lies in a bounded $(z,d)$ rectangle. Choose
$Z>0$ large enough that the localized $z$ interval lies in $(-Z,Z)$,
that $f(\pm Z)>d_{\max}+1$, and that $\log\sqrt2<Z$. Enlarge the $d$
interval to $[-M,M]$ so that it contains the localization interval,
$d_{\max}$, and $f([-Z,Z])$ in its interior. For this choice,
Proposition~\ref{p:scalar} gives
\[
 \partial_dG_\eps=-1+o(1),\qquad
 G_\eps(z,-M)>0>G_\eps(z,M)\qquad(|z|\le Z)
\]
for small $\eps$. The zero set is therefore a unique graph
$d=d_\eps(z)$ satisfying
\begin{equation}\label{e:graph}
 \|d_\eps-f+\chi_\eps\|_{C^2([-Z,Z])}\le C\eps.
\end{equation}
Indeed, divide \eqref{e:C2} by $\mu(c_\eps(d))$, which is bounded
away from zero with uniformly bounded derivatives. The resulting
function has $d$ derivative $-1+O(\eps)$. The equation itself and
its first two derivatives along the graph give \eqref{e:graph}.

Since $f'(z)=1-\es^{-2z}$ and $f''(z)=2\es^{-2z}$, $d_\eps$ is
strictly convex and has a single minimum at $z_\eps=O(\eps)$. Put
$d_{\mathrm S,\eps}=d_\eps(z_\eps)$. Then
\[
 d_{\mathrm S,\eps}=\dS-\chi_\eps+O(\eps),\qquad
 d_\eps(z)=d_{\mathrm S,\eps}
   +\tfrac12d_\eps''(z_\eps)(z-z_\eps)^2+o((z-z_\eps)^2)
\]
as $z\to z_\eps$ for fixed small $\eps$, with
$d_\eps''(z_\eps)\to2$. Since $c_\eps'(d)>0$, this is a
nondegenerate fold in the prescribed norm. The variable $z$ is
recovered from the solution by \eqref{e:z}, so distinct roots cannot
represent the same orbit. Proposition~\ref{p:exhaust} and the
localization lemma prove the exact count, including nonexistence for
every smaller norm, and
\begin{equation}\label{e:actualS}
 \cS(\eps)=c_\eps(d_{\mathrm S,\eps}).
\end{equation}
In particular, the infimum defining $\cS$ is attained. For
$d_{\mathrm S,\eps}<d\le d_{\max}$ let $z_-^\eps(d)<z_+^\eps(d)$ be
the two roots. For fixed $d>\dS$ they converge to the two roots of
$f(z)=d$, and \eqref{e:limitlevel} follows from \eqref{e:Jlimit}.
The same argument permits $d$ to vary with a limiting value strictly
above $\dS$.

\subsection{An exact minimax formula}
With $\eps,d$ fixed, write $U(z)=T_t V_\eps(z,d)$ and
$z_\pm=z_\pm^\eps(d)$ in this subsection. The curve $U$ is
continuous into $X$. Indeed $Y\hookrightarrow X$ and the dilation
group is strongly continuous on $X$ by density and local
boundedness. By \eqref{e:Jder} and $\partial_dG_\eps<0$, its energy
increases up to $z_-$, decreases strictly from $z_-$ to $z_+$, and
then increases again. Set $u_\pm=U(z_\pm)$.
Proposition~\ref{p:exhaust}(i) gives
\begin{equation}\label{e:minslice}
 \Ee(U(z))=\min\bigl\{\Ee(w):w\in S_c,\
      \|\nabla w\|_2=\ell\eps^{-1/2}\es^z\bigr\}\qquad (|z|\le Z).
\end{equation}
Consequently $u_+$ is a strict local minimum on the mass sphere
modulo the symmetries, and $\Ee(u_+)<\Ee(u_-)$. Let $\Gamma$ be the
continuous paths in $S_c$ from $U(-Z)$ to $u_+$. Every such path
crosses the gradient sphere at $z_-$, while the portion of $U$
between the two endpoints realizes the upper bound. Hence
\begin{equation}\label{e:mp}
 \Ee(u_-)=\inf_{\gamma\in\Gamma}\max_{s\in[0,1]}\Ee(\gamma(s))
       >\max\{\Ee(U(-Z)),\Ee(u_+)\}.
\end{equation}
This characterization uses paths in the full space. In particular no
restriction to radial deformations enters the mountain-pass level.

\subsection{The energy threshold}
On the stationary curve $d=f(\log r)$ the reduced energy is
\begin{equation}\label{e:stationary}
 F_d(r)=\frac{r^2}{4}(2-r^2).
\end{equation}
In the range under consideration the smaller root satisfies
$-Z<z_-\le z_\eps\to0$. Compactness, \eqref{e:graph} and
\eqref{e:Jlimit} show that its energy is positive uniformly after
rescaling. The fold energy has rescaled limit $1/4$. On the larger
branch the limiting sign changes at $z=\log\sqrt2$, for which
$f(z)=\dE$.

Take fixed $d_1,d_2$ with $\dS<d_1<\dE<d_2<d_{\max}$. At
$c=c_\eps(d_1)$ both critical levels are positive for small $\eps$.
Theorem~\ref{t:energy} implies $c_\eps(d_1)<\cE(\eps)$, since a
nonpositive minimum would be a critical value. At $c=c_\eps(d_2)$
the larger-gradient solution has negative energy, so
$\cE(\eps)<c_\eps(d_2)$. As $d_1,d_2$ may be taken arbitrarily close
to $\dE$, the inverse coordinate $d_{\mathrm E,\eps}=\widehat
d_\eps(\cE(\eps))$ converges to $\dE$. At this norm the zero minimum
is attained by Theorem~\ref{t:energy}, and only the larger root can
give that value. Write $z_{\mathrm E,\eps}=z_+^\eps(d_{\mathrm
E,\eps})$. It tends to $\log\sqrt2$ by \eqref{e:graph}.

For $|z|\le Z$ put $c(z)=c_\eps(d_\eps(z))$. By \eqref{e:Jlimit},
\eqref{e:graph} and \eqref{e:stationary},
\[
 \frac{J_\eps(z,d_\eps(z))}{\mu(c(z))}
    =\frac{\es^{2z}}4(2-\es^{2z})+O(\eps).
\]
The leading term has derivative $-2$ at $\log\sqrt2$. Its value at
$z_{\mathrm E,\eps}$ is $O(\eps)$, so $z_{\mathrm
E,\eps}=\log\sqrt2+O(\eps)$. Substitution into \eqref{e:graph}
yields
\begin{equation}\label{e:actualE}
 \cE(\eps)=c_\eps(d_{\mathrm E,\eps}),\qquad
 d_{\mathrm E,\eps}=\dE-\chi_\eps+O(\eps).
\end{equation}
This and \eqref{e:actualS} give \eqref{e:expand} since
$5\eps\chi_\eps=45\eps^2W_\eps$. To check the precision of the gap,
write $\mu_j=\mu(c_j(\eps))$. Then
\[
 \mu_{\mathrm E}-\mu_{\mathrm S}=5\eps(\dE-\dS)+O(\eps^2),\qquad
 \mu_{\mathrm E}^2+\mu_{\mathrm E}\mu_{\mathrm S}+\mu_{\mathrm S}^2
     =3(1+10\eps W_\eps)+O(\eps).
\]
Factoring the difference of cubes proves \eqref{e:gap}.

By Theorem~\ref{t:energy} and the exact count, $u_+$ is the sole
minimizing orbit at and above $\cE(\eps)$ in this range. Below
$\cE(\eps)$ every critical value is strictly positive. This proves
Theorem~\ref{T2} and the geometric part of Theorem~\ref{t:fold}.

\subsection{The barrier close to the fold}
The differentiable reduction controls the coalescence of the two
levels even when their distance is smaller than the error in the
leading expansion. In the next result the distance is measured from
the actual fold at the given $\eps$.

\begin{corollary}\label{c:barrier}
Let $\eps\downarrow0$ and $\eta=d-d_{\mathrm S,\eps}\downarrow0$
with $\eta>0$. There is no condition on their relative rates. Then
\begingroup\setlength{\arraycolsep}{0.14em}
\begin{eqnarray}
 z_\pm^\eps(d) &=& z_\eps\pm\sqrt{\eta}\,(1+o(1)),\label{e:split}\\
 \frac{10b\eps}{a^2}\bigl(\Ee(u_-)-\Ee(u_+)\bigr) &=& \frac{16}{3}\eta^{3/2}(1+o(1)).\label{e:barrier}
\end{eqnarray}
\endgroup
\end{corollary}
\begin{proof}
By strict convexity and \eqref{e:graph}, both roots tend to zero. On
the intervening interval $d_\eps''=2+o(1)$ uniformly. Taylor's
formula at $z_\eps$ proves \eqref{e:split}. Set
$z=z_\eps+\sqrt\eta\,y$. For bounded $y$ we have, uniformly,
\[
 d_\eps(z)-d=\eta(y^2-1+o(1)),\qquad
 G_\eps(z,d)=\eta(y^2-1+o(1)).
\]
The second equality follows from the mean value theorem in $d$ and
$\partial_dG_\eps=-1+o(1)$. Integrate $-\partial_zJ_\eps$ from
$z_-^\eps(d)$ to $z_+^\eps(d)$ using \eqref{e:Jder}. After dividing
by $\eta^{3/2}$ the limit is $4\int_{-1}^{1}(1-y^2)\dd y=16/3$.
\end{proof}

\begin{remark}
The difference in integrated mass is
\[
 \cE(\eps)^2-\cS(\eps)^2
 =30c_*^2\left(\tfrac12\log 2-\tfrac14\right)
      \eps(1+25\eps W_\eps)+O(\eps^2).
\]
This follows by multiplying \eqref{e:gap} by $\cE+\cS=2c_*(1+15\eps
W_\eps)+O(\eps)$. The orbit count in Theorem~\ref{T2} is uniform up
to $c_\eps(d_{\max})$ for fixed $d_{\max}$. Classifying all critical
levels at a fixed $c>c_*$ as $\eps\to0$ is a separate question.
\end{remark}

\section{The constrained Morse index and the kernel}\label{s:index}

For a solution $u$ in the range of Theorem~\ref{T2}, let $\mathcal
H_u=\{h\in H^1:(u,h)_2=0\}$. Set $M_u=a+b\De(u)$ and
$\ell_u[h]=\int\Ae(\nabla u)\cdot\nabla h\dx$. The second variation
of the Lagrangian on $\mathcal H_u$ is the symmetric form
\begingroup\setlength{\arraycolsep}{0.14em}
\begin{eqnarray}
 \B_u(h,k) &=& M_u\int D\Ae(\nabla u)\nabla h\cdot\nabla k\dx
       +2b \ell_u[h]\ell_u[k]\nonumber\\
 &&\quad -(p-1)\int |u|^{p-2}hk\dx-\lambda(h,k)_2 .
 \label{e:hessian}
\end{eqnarray}
\endgroup
Here $\nabla u$ is bounded by the profile construction, so the form
extends continuously to $H^1$. It is obtained by differentiation
along smooth variations and agrees with the second directional
variation on $X$, by dominated convergence using the logarithmic
growth of $D\Ae$. For example, for $|s|\le1$ the density
$|D\Ae(\nabla u+s\nabla h)|\,|\nabla h|^2$ is bounded by
$C_u\Phi_1(|\nabla h|)$ for $h\in X$. We use the maximal dimension
of a negative definite subspace of $\mathcal H_u$ as the index.
Density of $X\cap\mathcal H_u$ gives the same index on the Orlicz
tangent space. The constrained kernel consists of those $h$ for
which $\B_u(h,k)=0$ for all $k\in\mathcal H_u$.

\begin{lemma}\label{l:decay}
At fixed small $\eps$ and parameters in the rectangle, the radial
profile $V$ and its first two radial derivatives decay
exponentially. The map $z\mapsto U(z)=T_t V_\eps(z,d)$ is
differentiable into $H^1$ at fixed $d$.
\end{lemma}
\begin{proof}
In \eqref{e:ode}, $V(s)\to0$ since $V$ is uniformly continuous and
square integrable. On $s\ge R$ with $R$ large, $V^{p-2}\le-\nu/2$.
Thus $V$ is a subsolution of
\[
 -s^{-2}(s^2 m(w'))'+\eta w=0,\qquad \eta=-\nu/2>0 .
\]
A supersolution is $W(s)=V(R)\exp(-\alpha(s-R))$ for small
$\alpha>0$. Indeed $m(W')\le0$ and $\alpha^2\sup_{|q|\le\alpha
V(R)}m'(q)<\eta$. Testing the difference by $(V-W)_+$ on the
exterior domain gives $V\le W$ by monotonicity. This test is
justified by exterior cutoffs since both functions are in $H^1$
there and their gradients are bounded.

The integral in \eqref{e:ode} converges as $s\to\infty$. If its
limit were nonzero, $m'(0)>0$ would give $V'(s)\sim C s^{-2}$ for
$C\ne0$, contradicting the exponential bound on $V$. The tail
formula then gives exponential decay of $V'$, and differentiation of
\eqref{e:ode} gives it for $V''$. Near zero the bounds from
Proposition~\ref{p:implicit} apply. In particular $\Lambda V=\frac32
V+x\cdot\nabla V$ is in $H^1$ and the dilation derivative is
\[
 W_z:=\partial_z U(z)=T_t(\Lambda V+V_z).
\]
This follows by differentiating the dilation of the fixed profile
and using strong continuity on the difference quotient of the
varying profile. The same bounds give $W_z\in X$ and $\partial_j
U\in X$.
\end{proof}

\begin{proof}[Completion of the proof of Theorem~\ref{t:fold}]
We take $u=U(z)$ at a root of $\sigma_\eps(z,d)=0$. Translations of
$u$ have the same multiplier, and differentiation gives
$\B_u(\partial_j u,k)=0$ for all $k\in\mathcal H_u$. To separate
translations, use the subspace
\[
 \mathcal Y_u=\{h\in\mathcal H_u:(\nabla u,\nabla h)_2=0,\
                         (h,\partial_j u)_2=0,\ 1\le j\le3\}.
\]
For $h=T_t w\in\mathcal Y_u$, the constraints on $w$ are
orthogonality to $V$, to its gradient in the gradient pairing, and
to $\partial_jV$. As $V\to Q_*$ in $H^1$, they approach those of
Lemma~\ref{l:gap}. Dropping the nonnegative rank-one term in
\eqref{e:hessian} and using $D_\xi \A_t\ge I$ gives
\[
 t^{-4}\B_u(h,h)\ge K_t(V)\|\nabla w\|_2^2
          -\nu\|w\|_2^2-(p-1)\int V^{p-2}w^2\dx
       \ge \frac{\kappa}{3}\|w\|_{H^1}^2
\]
for all sufficiently small $\eps$, uniformly on the rectangle. The
last step uses $K_t(V)\to b$, $\nu\to-\omega_*$ and $V\to Q_*$ in
$L^p$.

For every $z$, the projected equation in the original variables is
\begin{equation}\label{e:projectedU}
 \Ee'(U(z))[h]=t^4\nu(U(z),h)_2+t^2\sigma(\nabla U(z),\nabla h)_2 .
\end{equation}
Differentiating at the root for a fixed test $h\in\mathcal H_u$
yields
\begin{equation}\label{e:cross}
 \B_u(W_z,h)=t^2\partial_z\sigma\,(\nabla u,\nabla h)_2 .
\end{equation}
For justification, the gradients of $U$ are locally bounded in
$L^\infty$ with respect to $z$ at fixed $\eps$, and the difference
quotients converge in $H^1$ by Lemma~\ref{l:decay}. The mean value
formula for the flux gives the differentiated identity first for
smooth tests and then by continuity for $H^1$ tests. More
explicitly, the uniformly bounded averaged matrices of $D\Ae$
converge in measure locally to $D\Ae(\nabla u)$, while the gradient
difference quotients converge strongly in $L^2$. The term with
$\partial_z(t^4\nu)$ vanishes by tangency. Differentiating the two
norms gives
\[
 (u,W_z)_2=0,\qquad (\nabla u,\nabla W_z)_2=t^2 .
\]
Thus $W_z$ is a radial complementary direction and
\[
 \B_u(W_z,W_z)=t^4\partial_z\sigma
       =10b\eps t^4\,\partial_zG_\eps(z,d).
\]
The space $\mathcal H_u$ is the direct sum of $\mathcal Y_u$, the
three translations and $\R W_z$. Indeed translations preserve both
norms and $W_z$ is radial. All mixed pairings in this decomposition
vanish by \eqref{e:cross} and translation invariance. On the
solution graph, $\partial_zG_\eps=-(\partial_dG_\eps)d_\eps'(z)$,
with $\partial_dG_\eps<0$. This proves both index assertions,
nondegeneracy modulo translations at simple roots, and the
one-dimensional increase of the kernel at the fold.
\end{proof}

\section{Two scales above the classical threshold}\label{s:concentration}
\subsection{Uniform concentration of global minimizers}

The natural comparison scale is $\exp(\xi_\eps)$. At a fixed
supercritical norm it is exponentially large in $1/\eps$. For
varying norms the relevant condition is simply
$\eps\exp(2\xi_\eps)\to\infty$. This makes the quadratic energy
negligible on the comparison scale.

\begin{proof}[Proof of Theorem~\ref{T4}]
Take any sequence as in the theorem and extract a subsequence such
that $c\to c_0\in[c_*,\bar c]$. Write $\mu=\mu(c)$ and set
\[
  m_\eps=\frac{\Ie(c)}{\eps\exp(4\xi_\eps)},\qquad
  \Psi_{c_0}(s)=\frac{b\mu(c_0)}2\es^{4s}(5s+h_{c_0}).
\]
The inverse coordinate to \eqref{e:window} gives
\begin{equation}\label{e:negexp}
 \eps\exp(2\xi_\eps)=\ell^2
       \exp\bigl(2\widehat d_\eps(c)+2h_*/5\bigr)\longrightarrow\infty .
\end{equation}
For fixed $s\in\R$ use $T_t Q_c$ with $t=\exp(\xi_\eps+s)$. Since
$g_c(Q_c)=1$ and \eqref{e:test} is locally uniform in $c$, we have
$L_t(Q_c)=\mu+\eps(5s+h_c+o(1))$. From \eqref{e:exact},
\[
 m_\eps\le
 \frac{a\es^{2s}L_t(Q_c)}{2\eps\exp(2\xi_\eps)}
 +\frac b4\es^{4s}\frac{L_t(Q_c)^2-\mu^2}{\eps}.
\]
The first term tends to zero by \eqref{e:negexp}. Thus
\begin{equation}\label{e:prefupper}
 \limsup_{\eps\downarrow0}m_\eps\le\Psi_{c_0}(s)
              \qquad(s\in\R).
\end{equation}
The function $\Psi_{c_0}$ has a strictly negative minimum. Hence
$\Ie(c)<0$ eventually and Theorem~\ref{t:energy} gives a minimizer.
Moreover $\Ie(c)\to-\infty$ since $\eps\exp(4\xi_\eps)\to\infty$.
For any minimizer write $u_\eps=T_{t_\eps}v_\eps$ with
$v_\eps\in\M_c$. The bound $\Ee(u_\eps)\ge-b\mu^2t_\eps^4/4$ implies
$t_\eps\to\infty$.

Put $g=g_c(v_\eps)$, $L=L_{t_\eps}(v_\eps)$ and
\[
  s_\eps=\log t_\eps-\xi_\eps,\qquad
  R_\eps=H_{t_\eps}(v_\eps)-5g\log t_\eps .
\]
Negativity gives $1\le L<\mu g$, so $1/\mu(\bar c)<g\le1$. By
\eqref{e:trunc}, $R_\eps\ge-C$ uniformly. The exact cancellation
\begin{equation}\label{e:residual}
 0>\frac{L-\mu g}{\eps}
      =\frac{1-g}{\eps}+5g s_\eps+R_\eps
\end{equation}
bounds $s_\eps$ from above. Dropping the nonnegative quadratic term
in \eqref{e:exact} gives
\[
 m_\eps\ge\frac b4\es^{4s_\eps}(L+\mu g)
   \left(\frac{1-g}{\eps}+5g s_\eps+R_\eps\right)
       \ge-C'\es^{4s_\eps}(1+|s_\eps|).
\]
If $s_\eps$ tended to $-\infty$ on a subsequence this would
contradict \eqref{e:prefupper} at the minimum of $\Psi_{c_0}$. Thus
$s_\eps$ stays bounded, even if $c_0=c_*$.

It follows from \eqref{e:residual} that $1-g=O(\eps)$, $R_\eps=O(1)$
and $L=\mu+O(\eps)$. Lemma~\ref{l:compact} yields convergence to
$Q_{c_0}$ modulo signs and translations. Continuity of $c\mapsto
Q_c$ proves \eqref{e:profile}. On any further subsequence where
$s_\eps\to s_0$, inequality \eqref{e:fatou} gives $\liminf R_\eps\ge
h_{c_0}$. Retaining the middle expression of the lower bound above
and discarding only $(1-g)/\eps\ge0$, we find
\[
 \Psi_{c_0}(s_0)\le\liminf m_\eps
 \le\limsup m_\eps\le\inf_{s\in\R}\Psi_{c_0}(s).
\]
The unique minimizer is $s_{c_0}=-1/4-h_{c_0}/5$ and the minimum is
$-5b\mu(c_0)\es^{4s_{c_0}}/8$. Consequently $s_\eps-s_c\to0$ and
$m_\eps+(5b\mu/8)\es^{4s_c}\to0$, which prove \eqref{e:rate} and
\eqref{e:irate}. Every initial sequence admits this argument.
Failure of any stated uniform bound would supply a sequence
contradicting it.

Finally $\xi_\eps+s_c=W_\eps+\widehat d_\eps(c)-1/4+(h_*-h_c)/5$.
When $c\to c_*$ the last term tends to zero and $\mu(c)\to1$, as
required.
\end{proof}

\subsection{Continuation of the mountain-pass branch}

The smaller-gradient solution admits a continuation to fixed norms.
The key uniform estimate concerns only one derivative with respect
to the scale.

\begin{proposition}\label{p:continuation}
Fix $\bar c>c_*$. For all sufficiently small $\eps>0$ the branch
$u_-$ continues as a continuous family of positive radial solutions
on $(\cS(\eps),\bar c]$. Each has positive energy, constrained index
one and just the translation kernel. For a fixed $c\in(c_*,\bar c]$
define
\[
 t_0=\left(\frac{a}{b(\mu(c)^2-1)}\right)^{1/2},\qquad
 \Gamma_c=\{\gamma\in C([0,1],S_c):\
  \|\nabla\gamma(0)\|_2\le t_0/2,\ \Ee(\gamma(1))<0\}.
\]
Then, as $\eps\downarrow0$,
\begingroup\setlength{\arraycolsep}{0.14em}
\begin{eqnarray}
 \|u_--T_{t_0}Q_c\|_{H^1} &=& O(\eps),\label{e:lowstate}\\
 \inf_{\gamma\in\Gamma_c}\max_{s\in[0,1]}\Ee(\gamma(s))
   =\Ee(u_-) &=& \frac{a t_0^2}4+\eps\frac{(a+b t_0^2)t_0^2}{2}H_{t_0}(Q_c)
         +O(\eps^2).\label{e:lowmp}
\end{eqnarray}
\endgroup
\end{proposition}
\begin{proof}
Choose $0<\tau<t_0(\bar c)/3$, where $t_0(\bar c)$ is the displayed
scale at $\bar c$. For $c\in[c_*,\bar c]$ and $\tau\le
t\le\ell/\sqrt\eps$, set $y=\log t$ and $\rho=\eps(1+\max\{y,0\})$.
At $\eps=0$ and fixed $t,c$, the reference triple for \eqref{e:proj}
is
\[
 (Q_c,-\omega_c,\sigma_0),\qquad
 \sigma_0=a/t^2+b-b\mu(c)^2 .
\]
The analogues of Lemma~\ref{l:gap} and \eqref{e:border} hold with
$Q_c,\omega_c$ and principal coefficient $b\mu(c)^2$. Indeed
\eqref{e:rescaleQ} transports the spectral estimate, and the
rank-one term in \eqref{e:border} still has coefficient $2b$. The
inverses are bounded uniformly by compactness in $c$.

The contraction in Proposition~\ref{p:implicit} therefore gives a
triple $(V,\nu,\sigma)$ within $O(\rho)$ of the reference triple in
$Y\times\R^2$, uniformly in this range. In this proof we write
$V,\nu,\sigma$ as functions of $(t,c)$ and take $y$ derivatives at
fixed $c$. Here \eqref{e:flux1} holds with $C\rho$ and $a/t^2$ is
bounded. The sign and decay proofs apply since
$K_t(V)-\sigma=b\mu(c)^2+O(\rho)$. Moreover
\begin{equation}\label{e:contder}
 \partial_c\sigma=-b(\mu^2)'(c)+O(\rho),\qquad
 \partial_y\sigma=-2a/t^2+O(\eps).
\end{equation}
For the first estimate differentiate the constraint with respect to
$c$ and use that the linearized inverse differs from its reference
value by $O(\rho)$. For the second, differentiate with respect to
$y$ and subtract the candidate derivative $(0,0,-2a/t^2)$. The two
constraint components of the residual vanish. In its flux, the
derivative of $a/t^2$ now multiplies $\A_t(\nabla V)-\nabla V$,
giving $O(t^{-2}\rho)=O(\eps)$ in $L^2\cap L^\infty$. The remaining
terms are $O(\eps)$ by \eqref{e:flux2} and $\partial_y
L_t=5\eps\beta_t$ at fixed $V$. The inverse bound proves
\eqref{e:contder}. No second derivative of the flux with respect to
its gradient argument is needed for this estimate.

Fix $Z_0>0$ so large that $\partial_y\sigma<0$ for $t\le t_{\rm
m}=\ell\es^{-Z_0}/\sqrt\eps$ in this interval. Also
$\partial_c\sigma<0$ and $\sigma(\tau,c)>0$. Apply the transition
result with $d_{\max}>f(-Z_0)+1$ and $Z>Z_0$. At $t_{\rm m}$ the two
profile constructions agree near $c_{\rm m}=c_\eps(d_\eps(-Z_0))$ by
local uniqueness. Thus $\sigma(t_{\rm m},c_{\rm m})=0$ on the
smaller-gradient branch. For $c_{\rm m}\le c\le\bar c$ there is
exactly one zero in $[\tau,t_{\rm m}]$ of this projected multiplier.
It depends continuously on $c$ and continues the branch. At such a
zero, \eqref{e:exact} and \eqref{e:Pexact} give
\[
 \Ee(T_tV)=\frac a4t^2 L-\frac58\eps t^4(a/t^2+bL)\beta>0 ,
\]
since the ratio of the subtracted term to the first is at most
$5\eps/2+\es^{-2Z_0}/2$. On the two-constraint tangent space
orthogonal to translations the form remains positive by the spectral
estimate at $Q_c$, since $K_t(V)=b\mu(c)^2+O(\rho)$ at a zero.
Formula \eqref{e:cross} with $y$ in place of $z$ and
$\partial_y\sigma<0$ gives the index and kernel as in
Section~\ref{s:index}.

Now fix $c\in(c_*,\bar c]$. For small $\eps$, $c>c_{\rm m}$ and
$2t_0<t_{\rm m}$. On $[t_0/2,2t_0]$ the estimates give a unique zero
$t_-=t_0+O(\eps)$ and $V=Q_c+O(\eps)$ in $Y$, proving
\eqref{e:lowstate} by smoothness of $t\mapsto T_tQ_c$. The profile
at $t_-$ minimizes energy on the corresponding gradient sphere.
Indeed a competing sequence with no greater energy would satisfy
$N(w)\to N(Q_c)$ in rescaled variables, since $L_t(w)\ge1$ and
$L_t(V)\to1$. Lemma~\ref{l:compact} and the comparison in
Proposition~\ref{p:exhaust}(i) apply with $\mathcal L$ replaced by
$-b\mu(c)^2\Delta+\omega_c-(p-1)Q_c^{p-2}$.

By \eqref{e:exact}, any negative-energy endpoint has gradient norm
greater than $\sqrt2\,t_0$. Every path in $\Gamma_c$ therefore
crosses the sphere at $t_-$. Conversely, $t\mapsto T_tV(t,c)$ on
$[t_0/2,2t_0]$ has energy derivative $t^3\sigma$ by \eqref{e:sigma}
and tangency. Its maximum occurs at $t_-$ and its terminal energy
tends to $-2at_0^2$. This proves the minimax equality. Finally, in
\eqref{e:exact} we have $N(V)=N(Q_c)+O(\eps^2)$ by the two norm
constraints, and $H_{t_-}(V)=H_{t_0}(Q_c)+O(\eps)$. The unperturbed
energy on $T_t Q_c$ is stationary at $t_0$. Expansion gives
\eqref{e:lowmp}.
\end{proof}

\subsection{A radial computation at finite $\eps$}
We illustrate the distinction between the limiting stationary curve
and a stationary solution at finite $\eps$. Take $a=b=1$,
$\eps=10^{-4}$ and $c=c_\eps(d)$. For the positive root $z_+(d)$ of
$f(z)=d$, the ratio of the limiting gradient scale to the
near-threshold prediction in Theorem~\ref{T4} is
\[
 \mathcal R_{\rm lim}(d)=\exp(z_+(d)-d+1/4)
              =\exp\bigl(-\es^{-2z_+(d)}/2\bigr).
\]
We compare this number with $\mathcal R_{\rm rad}=\exp(z_{\rm
rad}-d+1/4)$ from a radial boundary value problem at the indicated
$\eps$.

For reproducibility, let $q$ be the centered positive radial
solution of $-\Delta q+q=q^{p-1}$ in $\RN$, and write
$M_q=\|q\|_2^2$. Testing and the Pohozaev identity give $\|\nabla
q\|_2^2=6M_q$. By \eqref{e:Q},
\[
 R_c=\sqrt6\,c,\qquad
 C_c=\frac{c}{R_c^{3/2}\sqrt{M_q}},\qquad
 Q_c(x)=C_c q(x/R_c),\qquad c_*=(6b)^{3/2}M_q^2 .
\]
We find $c_*\simeq525.62619$ and $h_*\simeq-22.61544$ by radial
quadrature. Put $v(x)=C_c w(y)$, $y=|x|/R_c$,
$t=\ell\eps^{-1/2}\es^z$, and
\[
 s=t^5(C_c/R_c)^2|w'|^2,\qquad
 j=\bigl(1+\eps\log(1+s)+\eps s/(1+s)\bigr)w'.
\]
Equation \eqref{e:proj} at $\sigma=0$ becomes
\[
 -k y^{-2}(y^2j)' +\varpi w=|w|^{p-2}w,\qquad
 k=\frac{5\eps\es^{-2z}+L_t(v)}{\mu(c)^2},\qquad
 \varpi=-\nu/\omega_c .
\]
We solve for $w,j,z,k,\varpi$ by adaptive collocation on $[0,Y_0]$
with $j(0)=w(Y_0)=0$. Three integral variables impose $\|v\|_2=c$,
$\|\nabla v\|_2=1$ and the displayed relation for $k$. The initial
profile and scale are $q$ and $z_+(d)$.
\begin{center}
\small
\renewcommand{\arraystretch}{1.23}
\setlength{\tabcolsep}{11pt}
\begin{tabular}{ccccc}
\hline
$d$ & $c_\eps(d)$ & $z_{\rm rad}$ & $\mathcal R_{\rm lim}$ & $\mathcal R_{\rm rad}$\\
\hline
$1.8$ & $526.47609$ & $1.518541$ & $0.976663$ & $0.969031$\\
$2.3$ & $526.87083$ & $2.041795$ & $0.991608$ & $0.991828$\\
$3.2$ & $527.58187$ & $2.950897$ & $0.998627$ & $1.000897$\\
\hline
\end{tabular}
\end{center}
\noindent Increasing $Y_0$ from $26$ to $30$ and reducing the
collocation tolerance from $10^{-8}$ to $3\cdot10^{-9}$ changed each
radial ratio by less than $10^{-8}$. This is a refinement check. The
computation selects a stationary profile and does not certify global
minimality. In particular, the limiting ratio approaches one from
below, whereas the finite-$\eps$ ratio can exceed one.

\section{Concluding remarks}\label{s:end}

Dilation produces the common leading term of order $\eps|\log\eps|$.
The change of $h_c$ under normalization gives the next logarithmic
correction $-45\eps^2W_\eps$ in the cube-root coordinate. At the
precision of \eqref{e:expand}, the threshold separation is
determined by the fold at $r=1$ and the zero of the stationary
energy at $r=\sqrt2$. The integral $h_*$ cancels from the gap
through the order $\eps^2|\log\eps|$. The direct variational
argument in Section~\ref{s:concentration} connects this scale to
exponential concentration as soon as the inverse mass coordinate
tends to infinity.

At a fixed $c>c_*$ the continued mountain-pass state and a global
minimizer coexist for small $\eps$. The present argument gives
concentration of every minimizing family without a uniqueness claim
at fixed norm. At exponentially large scales the factor $\eps
t^{5/2}$ in \eqref{e:flux3} prevents direct use of the uniform
second-derivative estimates of Section~\ref{s:proj}. Moreover, the
localization of all critical profiles near an interpolation
optimizer in the transition range uses $\mu(c)\to1$. A
classification at fixed norm would require further control of the
other critical profiles.

\section*{Data Availability Statement}

Data sharing is not applicable to this article, as no datasets were
generated or analyzed during the current study.

\section*{Conflict of Interest}

The author declares that there are no conflicts of interest related
to this work.

\section*{Declaration of AI Use}

During the preparation of this manuscript, the author used ChatGPT
Plus (OpenAI) to improve the clarity, grammar, and style of the
text, as well as to assist in reviewing individual steps of the
mathematical proofs, formatting references, and verifying
bibliographic information, including digital object identifiers
(DOIs). The author assumes full responsibility for the accuracy,
originality, mathematical validity, and scientific content of the
manuscript.

\section*{Funding}

The author received no financial support for this research.

\noindent \textsc{$^{1}$ Khaled Khachnaoui}\\
$^{1}$ University of Kairouan, Preparatory Institute for Engineering
Studies \\Department of
 Mathematics\\Tunisia,\\
\texttt{k{\_}khachnaoui@yahoo.com} \\
\noindent \mbox{} \\

\end{document}